\documentclass[smallextended,envcountsect]{svjour3}
\usepackage{pifont}
\usepackage{epsfig,color,graphicx,subfigure,multirow,lscape}
\usepackage[colorlinks,linkcolor=blue,citecolor=blue]{hyperref}
\usepackage{tikz,cite}
\usepackage{graphicx,dsfont}
\usepackage{amsmath,amssymb,booktabs}
\usepackage{appendix}
\usetikzlibrary{arrows, automata}
\smartqed

\journalname{}
\newtheorem{thm}{Theorem}[section]
\newtheorem{cor}{Corollary}[section]
\newtheorem{rem}{Remark}[section]
\newtheorem{lem}{Lemma}[section]
\newtheorem{fact}{Fact}[section]
\newtheorem{algo}{Algorithm}[section]
\newtheorem{subr}{Subroutine}[section]

\newtheorem{asmp}{Assumption}[section]

\def\be{\begin{eqnarray}}
\def\ee{\end{eqnarray}}
\def\ben{\begin{eqnarray*}}
\def\een{\end{eqnarray*}}
\def\ba{\begin{array}}
\def\ea{\end{array}}
\def\bi{\begin{itemize}}
\def\ei{\end{itemize}}
\def\cH{{\mathcal H}}
\def\cX{{\mathcal X}}
\def\cY{{\mathcal Y}}{\normalsize }
\def\cO{{\mathcal O}}
\def\bR{{\mathbb R}}

\def\cL{{\mathcal L}}

\def\cG{{\mathcal G}}
\def\prox{{\rm Prox}}

\def\R{{\mathbb R}}
\def\dom{{\mathbf{dom}}}

\def\dist{{\rm dist}}
\def\nnb{\nonumber}

\begin{document}

\title{A line-search-free adaptive primal--dual algorithm via time-decoupled multiplier updates for structured nonbilinear saddle--point problems}
\titlerunning{Adaptive PDA via time-decoupled multiplier updates}
\author{Xiaokai Chang$^{1}$ \and  Jidong Deng$^1$ \and  Junfeng Yang$^2$}

\institute{1 \ \ School of Science, Lanzhou University of Technology, Lanzhou, Gansu, P. R. China.
Research supported by the National Natural Science Foundation of China (Grants 12571320 and 12161053). Email: xkchang@lut.edu.cn. \\
2 \ \ School of Mathematics, Nanjing University, Nanjing, P. R. China.
Research supported by the National Natural Science Foundation of China (Grants 12371301 and 12431011) and the Key Laboratory of NSLSCS of the Ministry of Education of China. Email: jfyang@nju.edu.cn.
}

\date{Received: date / Accepted: date}

\maketitle

\begin{abstract}
The central difficulty in designing adaptive primal--dual algorithms (PDAs) for structured nonbilinear saddle-point problems is a circular dependence, where the step size is estimated from the current gradient mapping, while this mapping depends on the multiplier updated by the very step size. Existing methods tackle this cycle only by using a line search or a Jacobi-type update.
This paper proposes a line-search-free Gauss--Seidel-type PDA based on a two-multiplier time-decoupling mechanism to break this cycle, in which the key point is the temporal separation of two distinct roles of the multiplier. This temporal separation makes the step-size rule causal and explicit, with a safeguard upper bound, and requires neither trial operator evaluations nor a priori knowledge of local Lipschitz constants. 
We establish global convergence of the iterates and an ergodic \(O(1/N)\) convergence rate, measured by the weighted-average objective residual and constraint violation.
Moreover, we derive a corrected ergodic $O(1/N)$ convergence rate measured by the absolute objective error and equality residual. For the linear case, we further develop a step-size rule that removes the safeguard upper bound of step sizes. Under metric
subregularity of the KKT mapping, we prove non-ergodic R-linear convergence and $O(\log(1/\varepsilon))$ iteration complexity after entering a neighbourhood of the solution set. Numerical experiments on LASSO, random quadratically constrained quadratic programs, and kernel matrix learning instances demonstrate the practical effectiveness of the proposed methods.
\end{abstract}

\keywords{Nonlinear saddle-point problem \and primal--dual algorithm \and adaptive step sizes \and ergodic sublinear convergence}

\subclass{49M29 \and  65K10 \and 65Y20 \and 90C25 }

\section{Introduction}
\label{sec:intro}
Let $\R^p$ and $\R^q$ be finite-dimensional Euclidean spaces, each endowed with an inner product and the induced norm, denoted by $\langle\cdot, \cdot\rangle$ and $\|\cdot\| =\sqrt{\langle\cdot,\cdot\rangle}$, respectively.
In this paper, we focus on the following nonlinear compositional convex optimization problem:
\be\label{primal}
\min_{x\in \R^q}\{P(x):=g(x)+s(x)+f(H(x))\},
\ee
where $f :\R^p \rightarrow(-\infty, +\infty]$ and $g :\R^q \rightarrow(-\infty, +\infty]$ are extended real-valued, closed, proper, convex functions; $s: \R^q \rightarrow\R$ is convex and locally $L_s$-smooth with constant $L_s > 0$; and $H: \R^q  \rightarrow \R^p$ is a nonlinear continuously differentiable operator.
The Legendre--Fenchel conjugate of $f$ is denoted by $f^*$, i.e., $f^*(y) = \sup_{x\in\R^p}\{ \langle y, x\rangle - f(x)\}$, $y\in\R^p$.
Since the biconjugate of $f$ is itself, i.e., $(f^*)^* = f$, see \cite{Rockafellar1970Convex}, problem \eqref{primal} can be represented as the following non-bilinear saddle-point problem:
\be\label{saddle_point}
\min_{x}~\max_{y}~ \{g(x)+\Phi(x,y)-f^*(y) ~\mid~ x\in \R^q, \; y\in \R^p\},
\ee
where $\Phi(x,y)=s(x)+\langle H(x), y\rangle$ is called the coupling term.

Define $l(y) := \min_{x\in \R^q}\{g(x)+s(x)+\langle H(x),y\rangle\}$ for $y\in\R^p$. Then, the
dual problem of \eqref{primal} is given by
\be\label{dual}
\max_{y\in \R^p}\left\{D(y) := l(y)-f^*(y)\right\}.
\ee
If problem \eqref{primal} admits a saddle point, i.e., if Assumption \ref{asmp-linear-y}(ii) below holds, then strong duality holds between \eqref{primal} and \eqref{dual}.
By introducing an auxiliary variable $w\in\R^p$, the primal problem \eqref{primal} can be equivalently written as the nonlinear equality-constrained problem
\be\label{two-block}
\min_{x\in\R^q, \, w\in\R^p}  \{\Psi(x,w) := g(x)+s(x)+f(w)  ~~|~~  \mathcal{H}(x,w)=H(x)-w=0\}.
\ee
If $s(x)=0$ and $H(x)=Kx$ with $K\in\R^{p\times q}$,  problem (\ref{saddle_point}) is called bilinear saddle point problem, as $\Phi(x,y)=\langle Kx,y\rangle$ is linear for both variables $x$ and $y$. By swapping the ``min" and the ``max" and   using the definition of conjugate function,  problem \eqref{saddle_point} with $\Phi(x,y)=\langle Kx, y\rangle$ can be transformed to the following dual maximization problem
\be\label{dual-bilinear}
\max_{y} \{-f^*(y) - g^*(-K^\top y)~\mid~ y\in \R^p\},
\ee
where $K^\top$ denotes the matrix transpose or adjoint operator of $K$.

Problems \eqref{saddle_point}-\eqref{dual-bilinear} arise in many applications, including signal and image processing, machine learning, statistics, mechanics, and economics, e.g., \cite{Chambolle2011A,Bouwmans2016Handbook,Long2026PDA, Yang2011Alternating,Bertsekas1982Projection} and the references therein. Specially, the problem \eqref{saddle_point} covers a broad class of optimization problems, e.g., convex optimization with nonlinear conic constraints,
\be\label{cone}
\min_{x\in\R^q} \{g(x)+s(x)~|~ H(x)\in -\mathcal{K}\},
\ee
where $\mathcal{K} \subseteq \R^p$ is a closed convex cone. Using Lagrangian duality, one can equivalently write \eqref{cone} as the saddle-point problem \eqref{saddle_point} with $f^*(y) = \iota_{\mathcal{K}^*}(y)$, the indicator function of $\mathcal{K}^*$, where $\mathcal{K}^*\subseteq  \R^p$ denotes the dual cone of $\mathcal{K}$. Model \eqref{cone} includes
linear programming (LP), quadratic programming (QP), quadratically constrained quadratic programming (QCQP), second-order cone programming (SOCP), and semidefinite programming
(SDP) as its subclasses. To solve these problems and their special cases, existing methods can be broadly divided into two categories. The first comprises variational inequality (VI) methods, which target the first-order optimality condition of \eqref{saddle_point}, examples include Tseng's forward-backward-forward (FBF) method \cite{Tseng2000A} and the forward-reflected-backward method \cite{Malitsky2020GFBS}. The second comprises primal--dual algorithm (PDA) methods, which alternately update the primal and dual variables, examples include the alternating direction method of multipliers (ADMM) \cite{GM75,GabM76}, the primal--dual hybrid gradient (PDHG) algorithm introduced by Chambolle and Pock \cite{Chambolle2011A,He2012Convergence}, and the PDA of Chang and Yang for linear problems \cite{ChY2020Golden,ChYZ2022GRPDAL} together with its generalized variants for nonlinear problems \cite{hamedani2021primal,CHYZ2026}.

Adaptive strategies have become a desirable feature of first-order optimization algorithms. Such strategies update algorithmic parameters dynamically and eliminate the need for a priori knowledge of problem-dependent constants, such as the Lipschitz constant. Although numerous primal--dual methods with adaptive step-size rules have been developed, most rely on line search, use Jacobi-type iterates based on aggregated variables, or are valid only in linear settings. To address these limitations, this paper introduces a Gauss--Seidel PDA tailored to the special non-bilinear saddle-point problem \eqref{saddle_point} with $\Phi(x,y)=s(x)+\langle H(x),y\rangle$.

\subsection{Related work on adaptive step sizes}
Existing primal--dual methods with constant step size have rigorous convergence guarantees and provable convergence rates (i.e., worst-case iteration-complexity bounds), but their theoretical results are inherently conservative, practical performance can often be improved substantially through more refined and robust step-size selection. In iterative optimization, the local geometry near each iterate may differ considerably from the global assumptions used in worst-case analysis. Consequently, a stable step size may be much larger than the value predicted by conservative theoretical bounds. This gap between theoretical analysis and practical performance motivates adaptive step-size strategies that use historical iterate information for online parameter estimation. We next review representative adaptive methods for the nonlinear saddle-point problem \eqref{saddle_point} and its reformulation \eqref{two-block}.

\textbf{Adaptive VI method}.
Malitsky \cite{Malitsky2019Golden} proposed the adaptive golden ratio algorithm (aGRAAL) for solving monotone VI problems. Its step sizes are computed from current iterate information, thereby avoiding backtracking line search. The resulting two-step scheme has guaranteed convergence and has served as a foundation for subsequent line-search-free adaptive methods.
By the first-order optimality condition, the saddle-point problem \eqref{saddle_point} is equivalent to a VI problem, see \cite{Malitsky2019Golden} for details. Applied to this VI problem, aGRAAL takes the form
\begin{equation}\label{gr-alg2}
\left\{
\begin{array}{rclrl}
  \bar{x}_n &=&  {\psi - 1 \over \psi} x_{n-1} + {1\over \psi} {\bar x}_{n-1},
  \;\; x_n &=& \prox_{\tau_n g}(\bar{x}_n - \tau_n \nabla_x\Phi(x_{n-1},y_{n-1})), \smallskip \\
  \bar{y}_n &=& {\psi - 1 \over \psi} y_{n-1} + {1\over \psi} {\bar y}_{n-1},
  \;\; y_n &=&\prox_{\tau_n f^*}(\bar{y}_n + \tau_n \nabla_y\Phi(x_{n-1},y_{n-1})),
\end{array}
\right.
\end{equation}
where $\psi\in (1,{\sqrt{5}+1 \over 2}]$, the step size $\tau_n$ is estimated from current iterate information and approximates the reciprocal of a local Lipschitz constant for the mappings $\nabla_x \Phi (x_{n-1}, y_{n-1})$ and $\nabla_y \Phi (x_{n-1}, y_{n-1})$.
However, \eqref{gr-alg2} is a Jacobi-type iteration that does not fully exploit the latest available information.

\textbf{Adaptive PDHG using line search}. Building on the classical PDHG of Chambolle and Pock \cite{Chambolle2011A,Chambolle2016ergodic} and its adaptive version \cite{Malitsky2018A} using line search (PDA-L), Hamedani and Aybat \cite{hamedani2021primal} considered the general problem \eqref{saddle_point} with a more general coupling term $\Phi(x,y)$ and proposed an adaptive PDA using a backtracking technique (denoted by APDB), which has the scheme
\be\label{pda_CP}
\left\{
\ba{l}
x_{n}=\prox_{\tau_n g}\big(x_{n-1}-\tau_n \nabla_x\Phi(x_{n-1}, y_{n-1})\big), \smallskip\\
z_{n}=(1+\delta)\nabla_y \Phi (x_{n}, y_{n-1}) -\delta\nabla_y \Phi (x_{n-1}, y_{n-1}), \smallskip\\
y_{n}=\prox_{\sigma_n f^*}\big(y_{n-1}+\sigma_n z_n\big),
\ea\right.
\ee
where $\delta>0$. Because the triple $(x_n,y_n,z_n)$ and the step sizes $\tau_n$ and $\sigma_n=\beta\tau_n$ must be determined simultaneously, a line-search procedure is adopted to obtain the convergence of APDB. Consequently, each additional line-search trial updates both variables, which can incur high computational cost. More recently,  restarted versions of APDB (rAPDB) with fixed-frequency restarts and (non-monotone) backtracking are proposed in \cite{aybat2026restarted} to improve numerical performance.

Following the extrapolation scheme in \cite{Chambolle2011A} and the adaptive strategy proposed in \cite{Malitsky2019Golden}, Latafat et al. \cite{Latafat2025Adaptive} extended adaptivity to proximal and primal-dual methods (denoted by adaPGM and adaPDM\(^+\) respectively) for solving special cases of problem \eqref{primal}. Nevertheless, the full adaptivity developed in \cite{Latafat2025Adaptive} is only based on the local properties of the gradient $\nabla s(x)$. To attain adaptivity for the linear operator $K$, line search remains indispensable for adaPDM\(^+\). This points to an additional level of adaptivity that has not yet been addressed, and underscores the difficulty of attaining full adaptivity in a line-search-free manner to solve problem \eqref{primal}, even for the case of $H(x)=Kx$.

On the other hand, motivated by the convex-combination technique and  adaptive strategy \cite{Malitsky2019Golden}, Chang and Yang proposed the golden ratio primal--dual algorithm (GRPDA) in \cite{ChY2020Golden} for bilinear saddle-point problems and extended it to nonbilinear cases with a line search strategy in \cite{CHYZ2026}:
\be\label{GRPDA}
\mbox{PDAc-L:}~~\left\{\ba{rcl}
 z_{n}&=&\frac{\psi-1}{\psi} x_{n-1} + \frac{1}{\psi}z_{n-1}, \smallskip \\
 x_{n}&=&\prox_{\tau_{n-1} g} \big(z_{n}-\tau_{n-1} \nabla_x \Phi(x_{n-1},y_{n-1})\big), \smallskip \\
 y_{n}&=&\prox_{\beta\tau_n f^*}\big(y_{n-1}+\beta\tau_n \nabla_y \Phi(x_{n}, y_{n-1})\big),
 \ea\right.\ee
where the step size $\tau_n$ is estimated by line search after updating $x_n$.
Unlike the method  \eqref{pda_CP} of Hamedani and Aybat, PDAc \eqref{GRPDA} generates $y_n$ and $\tau_n$ simultaneously, and then updates only the dual variable $y$ at each line-search trial instead of updating both variables.
These existing adaptive primal-dual methods avoid requiring prior knowledge of Lipschitz constants of gradient mappings when estimating step sizes and allow potentially much larger adaptive step sizes.

\textbf{Adaptive Jacobian ADMM without line search}. Recently, Jang et al. \cite{jang2026ALiA} proposed adaptive linearized ADMM (ALiA) for a general-form optimization problem with a linear constraint. Applied to the special case of \eqref{two-block} with $H(x)=Kx$, ALiA yields the following iterates:
\be\label{ALiA}
\left\{\ba{l}
x_{n}=\prox_{\tau_{n-1} g}(x_{n-1}-\tau_{n-1}\nabla s(x_{n-1})-\tau_{n-1} K^\top y_{n-1}),\\
w_{n}=\prox_{\tau_{n-1}f}(w_{n-1}+\tau_{n-1}  y_{n-1}),\\
y_{n}=y_{n-1}+\beta\tau_{n}\Delta_n,
\ea\right.\ee
where $\Delta_n=K(3x_{n}-2x_{n-1})-(3w_{n}-2w_{n-1})$ and the step size $\tau_n$ is selected from past and current iterates without line search.
Setting $u = (x, w)$, $\widetilde{s}(u)=s(x)$, $\widetilde{\Psi}(u)= g(x)+f(w)$, $\mathcal{A}(u)=Kx-w$, and $b=0$,
ALiA \eqref{ALiA} can be reformulated as
\ben
\left\{\ba{l}
u_{n}=\prox_{\tau_{n-1} \widetilde{\Psi}}(u_{n-1}-\tau_{n-1}\nabla\widetilde{s}(u_{n-1})-\tau_{n-1} \mathcal{A}^\top y_{n-1}),\\
y_{n} = y_{n-1}+\beta\tau_n (\mathcal{A} (3u_{n}-2u_{n-1})-b),
\ea\right.\een
which is a modification of the linearized proximal augmented Lagrangian method (ALM) for the linearly constrained problem
$\min_u \{\widetilde{\Psi}(u)+\widetilde{s}(u)~|~\mathcal{A}(u)=b\}$. In terms of its update rule, ALiA \eqref{ALiA} is also a Jacobi-type algorithm, and its effectiveness for the nonbilinear problem \eqref{saddle_point} has not been established theoretically.

\subsection{Motivations and contributions}
Optimization model \eqref{two-block} with specific nonlinear constraints is widely used in practice, and the development of efficient adaptive algorithms for such problems remains an active research direction.
Nevertheless, most existing adaptive algorithms either rely on line-search strategies \cite{Latafat2025Adaptive,CHYZ2026,aybat2026restarted} that incur additional computational overhead or use Jacobi-type iterates \cite{Malitsky2019Golden,jang2026ALiA} (see Table \ref{Table0}).
Motivated by these limitations, this paper aims at proposing an adaptive primal--dual method with Gauss--Seidel-type iterates and \textit{fully adaptive} \footnote{By \textit{fully adaptive} as in \cite{Malitsky2019Golden}, we mean that the method does not require linesearch or a priori knowledge of the local Lipschitz constants, and its step sizes are computed using current information about the iterates.} step-size rule for the structured optimization problem \eqref{two-block}. Our contributions are as follows.

\bi
\item[(i)] We introduce a proximal multiplier and an accepted multiplier with distinct roles. The proximal multiplier is formed using the previous step size and is then used to evaluate the gradient mapping and determine the next step size; the accepted multiplier is updated using the new step size and serves as the proximal center in the following iteration. This temporal separation makes the step-size rule causal and explicit, and yields a fully adaptive, line-search-free, Gauss--Seidel-type PDA (Algorithm \ref{algo2}) for the structured nonbilinear problem. It requires no trial operator evaluations and no a priori knowledge of local Lipschitz constants.
    To the best of our knowledge, this is the first Gauss--Seidel-type PDA with these features for this class of nonbilinear saddle-point problems.
\item[(ii)] Under the fully adaptive step-size rules, we establish the global convergence of the iterates and an $\cO(1/N)$ ergodic sublinear convergence rate, measured by the weighted-average objective residual and the norm of the weighted-average constraint residual. We construct a corrected ergodic output for which both the absolute objective error and the equality residual are $O(1/N)$. This corrected-output analysis yields explicit objective and feasibility bounds for nonlinear conic constraints. Under metric subregularity of the KKT mapping, we further establish non-ergodic R-linear convergence and $\cO(\log(1/\varepsilon))$ iteration complexity after entering a neighbourhood of the solution set.
      
\item[(iii)] For the linear case of $H(x)=Kx$, the proposed adaptive step sizes are computed explicitly by \eqref{cond-step-linear}, where the safeguard upper bound is removed. This step-size rule can be viewed as the parallel sum of two candidate step sizes $u_n=\frac{(2-\zeta)b_n}{a_n}$ and $v_n=\frac{3(2-\zeta)}{4}\tau_{n-1}$ since
    \ben
    \tau_n=\frac{(2-\zeta)b_n}{a_n+4b_n/(3\tau_{n-1})}=\frac{u_n v_n}{u_n+v_n},
    \een
    which is a smooth, symmetric, positively homogeneous aggregation of the two candidate step sizes and adjusts continuously to the local variation of the gradient mappings.
\item[(iv)] Numerical experiments on the linear case (LASSO problem) and the nonlinear case (QCQP and kernel matrix learning problems) show that the proposed algorithms are competitive with or faster than the comparison algorithms on the tested instances.
\ei

Table \ref{Table0} isolates the combination of features that distinguishes
the proposed method from closely related adaptive primal--dual schemes.

\begin{table}[htbp]
  \centering
  \caption{Comparison with related work.}\label{Table0}
  \begin{tabular}{c c c c c c c c}
  \toprule
  $\Phi(x,y)$ & Adaptive  & Functional &  Without & Gauss--Seidel & Extra & Linesearch\\
     & method & constraints$^\dag$ &  linesearch & type &  cost$^\S$ & cost\\
    \midrule
    \multirow{2}{*}{$\langle Kx,y\rangle$}
    & PDA-L\cite{Malitsky2018A}  & $\times$  & $\times$ & $\checkmark$ & no & \(\prox_{f^*}, \nabla_x\Phi\)\\
    & GRPDA-L\cite{ChYZ2022GRPDAL}  & $\times$  & $\times$ & $\checkmark$ & no  & \(\prox_{f^*}, \nabla_x\Phi\)\\
    \midrule
    \multirow{2}{*}{$s(x)+\langle Kx,y\rangle$}
    & adaPDM$^+$\cite{Latafat2025Adaptive}  & $\times$  & $\times$ & $\checkmark$ & no  & \(\prox_{f^*}, \nabla_x\Phi\) \\
    & ALiA\cite{jang2026ALiA}  & $\times$  & $\checkmark$ & $\times$ & no  & no \\
    \midrule
     \multirow{4}{*}{$s(x)+\langle H(x),y\rangle$}
    & APDB-yx\cite{hamedani2021primal}  & $\checkmark$ & $\times$ & $\checkmark$ & \(\nabla_y\Phi\) & $\clubsuit$ \\
    & rAPDB-yx\cite{aybat2026restarted}  & $\checkmark$ & $\times$ & $\checkmark$ & \(\nabla_y\Phi\) & $\clubsuit$ \\
    & PDAc-L\cite{CHYZ2026}   & $\checkmark$  & $\times$ & $\checkmark$ & no  & \(\prox_{f^*}, \nabla_x\Phi\)\\
    & aGRAAL\cite{Malitsky2019Golden}   & $\checkmark$  & $\checkmark$  & $\times$ & no & no \\
    \midrule
    & FulAda-PDA & $\checkmark$  & $\checkmark$ & $\checkmark$ & no  & no\\
    \bottomrule
  \end{tabular}\\
  \bi
  \item $^\dag$ This column indicates whether the method can handle the specific structured nonlinear coupling corresponding to constraint \(H(x)-w=0\) arising from problem \eqref{two-block}, i.e., \(\Phi(x,y)=s(x)+\langle H(x),y\rangle\).
  \item $^\S$ This column gives the extra operator cost in each iteration, i.e., the cost other than that of the four indispensable operators \(\prox_{g}\), \(\prox_{f}\) (or \(\prox_{f^*}\)), \(\nabla_x\Phi\) and \(\nabla_y\Phi\).
  \item $\clubsuit$ denotes the four indispensable operators.
  \ei
\end{table}

\subsection{Organization}
The rest of this paper is organized as follows. Section \ref{sec:asmp} states our assumptions and presents useful facts and notation. Section \ref{sec-GSPDA} is devoted to the two-multiplier splitting PDA scheme and its fully adaptive step sizes. The convergence analysis is also made in this section. In Section \ref{sec:linear-case}, we consider the linear case and remove the maximum step size hyperparameter.
Section \ref{sec:lin} establishes a linear convergence rate under local error bound. Section \ref{sec-test} reports numerical results on problems with linear and nonlinear coupling terms and demonstrates the benefits of the fully adaptive, line-search-free strategies. Finally, Section \ref{sec-Conclusion} concludes the paper and outlines future directions.

\section{Assumptions and preliminaries}
\label{sec:asmp}

\subsection{Preliminaries and notation}
As already mentioned above, the transpose operation of a matrix or a vector is denoted by superscript ``$\top$".
Let $h$ be an extended real-valued, closed, proper, convex function defined on a finite-dimensional Euclidean space $\R^m$.
The effective domain of $h$ is denoted by $\dom(h) := \{ x\in\R^m: h(x) < +\infty\}$, and the subdifferential of $h$ at $x\in \R^m$ is denoted by $\partial h(x) := \{\xi\in\R^m: \, h(y) \geq h(x) + \langle \xi, y-x\rangle \text{~for all~}y\in\R^m\}$. For a closed convex cone $\mathcal{K} \subseteq \R^m$, the dual cone $\mathcal{K}^*$ of $\mathcal{K}$ is defined by
\ben
\mathcal{K}^*= \{y \in \R^m~ |~ \langle y, x\rangle \geq0,~ \forall ~x\in \mathcal{K}\}.
\een
For $\lambda>0$, the proximal operator of $\lambda h$ is defined by
\begin{eqnarray*}\label{def:prox}
  \prox_{\lambda h}(x) := \arg\min_{y\in \R^m } \Big\{h(y) + {1\over 2\lambda }\|y-x\|^2\Big\}, \quad x\in \R^m,
\end{eqnarray*}
which is uniquely defined for every $x$. For any $\lambda > 0$ and $y\in \R^m$, the Moreau decomposition states that
\be\label{Morean}
y = \prox_{\lambda h}(y) + \lambda \prox_{{1\over\lambda} h^*}( {y \over \lambda}).
\ee
Let $y\in \R^p$ be the Lagrange multiplier, and define the Lagrange function of \eqref{two-block} by
\begin{align}\label{def:PhiL}
\cL(x,w,y)      :=   \Psi(x,w) + \langle y, H(x) - w\rangle, \;\; (x,w,y) \in\dom(g)\times\dom(f)\times\R^p.
\end{align}

We make the following assumption.
\begin{asmp}\label{asmp-linear-y}
(i) Assume that, for every $y\in \dom(f^*)$, the function $\langle H(x),y\rangle$ is convex in $x$.

(ii) Assume that problem \eqref{saddle_point} has at least one saddle point.
\end{asmp}

Under Assumption \ref{asmp-linear-y} (i), it follows that $f(H(x))=\sup_{y\in \dom f^*}\{ \langle H(x),y\rangle - f^* (y)\}$ is convex  in $x$ as well. This condition is sufficient but not necessary for the convexity of $f(H(\cdot))$: it constrains the parametrization $H$ rather than the convexity of problem \eqref{primal}. Under Assumption \ref{asmp-linear-y} (ii), strong duality holds between \eqref{primal} and \eqref{dual}, and there exists $(x^\star, y^\star)\in\dom(g)\times\dom(f^*)$ such that $P(x^\star)=D(y^\star)$.
Then $x^\star$ and $y^\star$ are optimal for the primal problem \eqref{primal} and the dual problem \eqref{dual}, respectively, and $(x^\star,y^\star)$ is a solution of the primal--dual problem \eqref{saddle_point}.
Define $w^\star := H(x^\star)$. Then, $(x^\star, w^\star)$ is a solution of \eqref{two-block} and $({x^{\star}}, {w^{\star}}, {y^{\star}})$ is a saddle point of $\cL(\cdot)$ defined in \eqref{def:PhiL}, i.e.,
\ben
\cL({x^{\star}},{w^{\star}},y) \leq  \cL({x^{\star}},{w^{\star}},{y^{\star}}) \leq \cL (x,w,{y^{\star}}) \text{~~for all~~} (x, w, y) \in \dom(g)\times \dom(f) \times \R^p.
\een
Let $\Omega$ denote the set of saddle points of $\cL(\cdot)$. Under Assumption \ref{asmp-linear-y}, $\Omega$ is nonempty; that is,
\be\label{def:Omegas}
\Omega = \left\{\ba{r}({x^{\star}}, {w^{\star}}, {y^{\star}}) \in \dom(g)\times \\
\dom(f)\times \dom(f^*)\ea ~\Big|~
\ba{l}
-\nabla s(x^{\star})-H'({x^{\star}})^\top y^\star \in \partial g({x^{\star}}) \\
{y^{\star}} \in \partial f({w^{\star}}), \,\, H({x^{\star}}) = {w^{\star}}
\ea\right\}\neq \emptyset.
\ee

\begin{asmp}[Local Lipschitz continuity] \label{asmp-0}
\bi
\item[(i)] Assume that $H:  \R^q\rightarrow \R^p$ is continuously differentiable. For any bounded subsets $\cX \subset \bR^q$ and $\cY \subset \R^p$, there exist constants $L_{xx}\geq 0$, $L_{xy}> 0$, and $L_{yx}>0$ such that
for any $x, \tilde{x} \in \cX \cap \dom(g)$ and $y, \tilde{y} \in \cY \cap \dom(f^*)$, we have
\ben
\|H(x)-H(\tilde{x})\|&\leq& L_{yx}\|x-\tilde{x}\|,\\
\| H'(x)^\top y - H' (\tilde{x})^\top\tilde{y}\| &\leq& L_{xx}\| x-\tilde{x}\| + L_{xy} \|y-\tilde{y}\|.
\een
\item[(ii)] Assume that $s: \R^q \rightarrow\R$ is $L_s$-smooth locally; that is, its gradient is locally Lipschitz continuous with constant $L_s > 0$:
    \ben
    \|\nabla s(x)-\nabla s(\tilde{x})\|&\leq& L_{s}\|x-\tilde{x}\|,
    \een
    for any $x, \tilde{x} \in \cX \cap \dom(g)$.
    \ei
\end{asmp}

We emphasize that the local Lipschitz continuity in Assumption \ref{asmp-0} is only for
theoretical analysis purposes. The proposed algorithm,  Algorithm \ref{algo2}, does not require a priori knowledge of the Lipschitz constants in the sense that it does not depend on the local Lipschitz constants $L_{xy}, L_{xx}$, $L_{yx}$ or $L_s$ in Assumption \ref{asmp-0}, nor on any other parameters associated with the problem \eqref{two-block}. The boundedness of iterates is obtained a posteriori from Lemma \ref{lem-en-1}. Accordingly, Assumption \ref{asmp-0} only needs to hold on the closure of the iterate sequence.

\begin{asmp}\label{asmp-prox}
  Assume that the proximal operators of $f$ and $g$ either have closed-form expressions or can be evaluated efficiently.
\end{asmp}

Under Assumption \ref{asmp-prox}, the proximal operators of $f^*$ and $g^*$ are also computable by the Moreau decomposition theorem \cite[Theorem 31.5]{Rockafellar1970Convex}.

For the remainder of this section, we fix an arbitrary primal--dual solution triple $({x^{\star}}, {w^{\star}},{y^{\star}})\in \Omega$ and define $\Psi^\star=\Psi({x^{\star}}, {w^{\star}})$.
Furthermore, we define
\be\label{def:Js}
J(x,w,y)
:= \cL(x,w,y)  - \cL({x^{\star}},{w^{\star}}, y)
= \Psi(x,w)  - \Psi^\star+\langle y, H(x)-w\rangle,
\ee
which will be used to establish convergence and convergence-rate results for the proposed algorithms.

\subsection{Facts and identities}
The following elementary facts and identities are used in the analysis.
\begin{fact}\label{fact_proj}
Let $h: \R^m\rightarrow (-\infty, +\infty]$ be an extended real-valued, closed, proper, convex function. Then, for any $\tau>0$ and $x\in \R^m$, it holds that $z = \prox_{\tau h}(x)$ if and only if
$h(y) \geq h(z)+ {1\over \tau}\langle x-z, y-z\rangle$ for all $y\in \R^m$.
\end{fact}
\begin{fact}\label{fact_ab}
(i) Let $\{u_n\}$ and $\{v_n\}$ be nonnegative real sequences. If $u_{n+1} \leq u_n-v_n$ for all $n\geq1$, then $\lim_{n\rightarrow\infty}u_n$ exists and $\lim_{n\rightarrow \infty} v_n = 0$. (ii) If there exists $\varepsilon \in (0,1)$ such that $u_{n+1} \leq \varepsilon u_n + v_n$ for all $n \geq 1$ and $\sum_{n=1}^{\infty} v_n < \infty$, then $\sum_{n=1}^{\infty} u_n < \infty$.
\end{fact}
\begin{fact}\label{fact_uv}
For any $u, v\in\bR$ with $u + v > 0$ and any $a, b\in \bR^q$, it holds that $\frac{uv}{u+v}\|a+b\|^2\leq u\|a\|^2+v \|b\|^2$.
\end{fact}

\begin{fact}\label{fact_mediant}
For any $a_i, b\in \bR_{++}$ $(i=1,\ldots, 4)$, it holds that
\bi
\item[(i)] $\min\left\{\frac{a_1}{a_3}, \frac{a_2}{a_4}\right\}\leq b$ when $b=\frac{a_1+a_2}{a_3+a_4}$;
\item[(ii)] $a_1+\frac{b}{a_1^k}\geq b^{1/(k+1)}$ for any integer $k\geq1$.
\ei
\end{fact}
The proof of Fact \ref{fact_mediant} is given in Appendix \ref{proof:fact}, and the conclusions of the other facts follow directly.

For any $x, y, z\in \bR^m$ and $\alpha\in\bR$, the following identities hold:
\be
2\langle x-y, x-z\rangle&=&  \|x-y\|^2 +  \|x-z\|^2  -\|y-z\|^2,\label{id}\\
\|\alpha x+(1-\alpha)y\|^2&=& \alpha \|x\|^2+(1-\alpha)\|y\|^2-\alpha(1-\alpha)\|x-y\|^2.\label{id2}
\ee

\section{Fully adaptive PDA with two-multiplier decoupling structure}
\label{sec-GSPDA}
In existing primal-dual frameworks, the dynamic step size and the iterate update must jointly satisfy conditions essential to convergence. Consequently, the step size cannot be estimated from information already available at the current iterates, so a line search becomes unavoidable. To overcome this limitation, we propose a two-multiplier decoupling structure that differs from those used in existing methods and develop a fully adaptive step-size estimation mechanism for this structure. In this section, we introduce the multipliers decoupling structure of PDAc \eqref{GRPDA}, propose fully adaptive step sizes and provide its convergence analysis.

\subsection{Fully adaptive PDA scheme}
The resulting algorithm, denoted by FulAda-PDA, is summarized in Algorithm \ref{algo2}, whose step sizes are estimated by Subroutine \ref{subr2}. This section introduces the proposed algorithm scheme, stepsize strategy and their remarks.

\vskip5mm
\hrule\vskip2mm
\begin{algo}
[Fully adaptive PDA (FulAda-PDA)]\label{algo2}
{~}\vskip 1pt {\rm
\begin{description}
\item[{\em Step 0.}] Choose initial points $x_0=z_0\in \dom g$ and $y_0=\widetilde{y}_0\in \dom f^*$ and initial step size $\tau_0>0$. Choose parameter $\beta>0$. Set $h_0=\nabla s(x_{0})+H'(x_0)^\top \widetilde{y}_0$ and $n=1$.
\item[{\em Step 1.}] Compute
\be\label{zw_updating}
\left\{\ba{l}x_{n}=\prox_{\tau_{n-1} g}(z_{n-1}-\tau_{n-1}h_{n-1}),\\
w_{n} = \prox_{ f/(\beta\tau_{n-1})}\big(y_{n-1}/(\beta\tau_{n-1}) + H(x_{n})\big),\\
\widetilde{y}_{n}=y_{n-1}+\beta \tau_{n-1}e_n,\\
h_n=\nabla s(x_{n})+H'(x_n)^\top \widetilde{y}_n,
 \ea\right.\ee
where $e_n = H(x_n)-w_n$.
\item[{\em Step 2.}] Estimate $\tau_n$ using Subroutine \ref{subr2}, and update
\be\label{xy_updating}
\left\{\ba{l}z_n = \frac{1}{2}z_{n-1}+\frac{1}{2}x_n,\\
y_{n} = y_{n-1}+ \beta\tau_{n}e_n.
\ea\right.
\ee
Set $n\leftarrow n + 1$ and return to Step 1.
  \end{description}
}
\end{algo}
\vskip1mm\hrule\vskip5mm

The step size is estimated by using $a_n=\|h_n-h_{n-1}\|^2$ in Subroutine \ref{subr2}, while the gradient term $h_n=\nabla s(x_n)+H'(x_n)^{\top}\widetilde y_n$ depends on the multiplier $\widetilde y_n$. If $y_n$, which is determined by the new step size, were used directly, then \(a_n\) would depend on \(h_n\), and \(h_n\) would in turn depend on \(y_n\), so that $\tau_n$ and $h_n$ presuppose each other. This circular dependence is precisely why APDB, rAPDB and PDAc-L have to invoke a line search, and why aGRAAL resorts to a Jacobi-type iteration. To eliminate this circularity, we decouple the multiplier update as
\[
\widetilde y_n=y_{n-1}+\beta\tau_{n-1}e_n,
\qquad
y_n=y_{n-1}+\beta\tau_n e_n.
\]
Specifically, the first multiplier \(\widetilde y_n\) is constructed using the old step size $\tau_{n-1}$, based on which $h_n$ is computed and the new step size $\tau_n$ is determined; the second multiplier $y_n$ is then updated using $\tau_n$. This timing decoupling breaks the cycle between the step size and the multiplier within a single iteration, without increasing the number of operator calls per iteration. Consequently, the overall computational cost remains comparable to that of fixed-step PDAc \eqref{GRPDA}. This constitutes a genuinely new mechanism arising from the decoupling of multiplier updating and step-size determination, rather than mere parameter tuning. For the two roles of multiplier in details, see Section \ref{subsec:two roles}.

\begin{rem}\label{rem-algo2}
We give the following remarks on Algorithm \ref{algo2}.
\bi
\item[(1)] \textbf{No additional computational cost.} Algorithm \ref{algo2}, together with Subroutine \ref{subr2}, has the same leading per-iteration cost as PDAc with fixed step sizes in \eqref{GRPDA}. Each iteration requires one evaluation of each proximal operator, $\prox_{\tau g}$ and $\prox_{f/\sigma}$ (or $\prox_{\sigma f^*}$ by \eqref{tilde-y-f}), and one evaluation of each gradient mapping, $\nabla_y \Phi(x,y)=H(x)$ and $\nabla_x \Phi(x,y)=\nabla s(x)+H'(x)^\top y$.
\item[(2)] \textbf{Primal-dual ratio parameter.} The parameter $\beta> 0$ must be manually tuned, and this is a limitation shared by adaptive primal-dual method \cite{Malitsky2018A,ChYZ2022GRPDAL,Latafat2025Adaptive,jang2026ALiA}.
\item[(3)] \textbf{Bilinear case.} When constant step sizes are used, i.e., $\tau_n=\tau_{n-1}=\tau$ and $\sigma=\beta\tau$, we have $\widetilde{y}_{n}=y_{n}$, so only one dual variable is needed. For bilinear problems ($s=0, H(x)=Kx$), Algorithm \ref{algo2} reduces to GRPDA \cite{ChY2020Golden}, whose iterates are
\ben
\left\{\ba{l}x_n=\prox_{\tau g}(z_{n-1}-\tau K^\top y_{n-1}),\\
y_{n}=\prox_{\sigma f^*}(y_{n-1}+\sigma Kx_{n}),\\
z_{n}=\frac{1}{2}z_{n-1}+\frac{1}{2}x_n.
\ea\right.\een
\ei
\end{rem}

\vskip5mm
\hrule\vskip2mm
\begin{subr}
[Estimate step size $\tau_n$ for Algorithm \ref{algo2}]\label{subr2}
{~}\vskip 1pt {\rm
\begin{description}
\textbf{Parameters:} a sufficiently large $1<\tau_{\max}$ and $0<\zeta<\frac{1}{2}$ close to zero (e.g., $\tau_{\max}=10^{6}$ and $\zeta=10^{-6}$).

\textbf{Initialize:} $\tau_{-1}=\tau_0\leq\tau_{\max}$, $w_{0} = \prox_{ f/(\beta\tau_{0})}\big(y_{0}/(\beta\tau_{0}) + H(x_{0})\big)$, and $e_0 = H(x_0)-w_0$.
\bi
\item[(i)] Set $\delta_{n-1}=\frac{\tau_{n-1}}{\tau_{n-2}}$, $\eta_{n-1}= 4 - \frac{8}{3}\delta_{n-1}$ and $\triangle x_n=x_{n}-x_{n-1}$. Compute
 \ben
a_n&=&\|h_n-h_{n-1}\|^2,\\
b_n&=&\frac{(1-\zeta)\phi_{n-1}}{\tau_{n-1}} +\beta((2-\zeta)\tau_{n-2}-\tau_{n-1})\|e_{n-1}\|^2,
\een
where $\phi_{n-1}:=\frac{\delta_{n-1}\eta_{n-1}}{2}\max\{\|x_{n-1}-z_{n-1}\|^2, \|\triangle x_{n}\|^2\}$.
\item[(ii)] If \(b_n=0\), terminate and return \((x_n,w_{n-1},\widetilde{y}_{n-1})\in\Omega\). Otherwise estimate $\tau_n$ by
\be\label{cond-step}
\tau_n=\min\left\{\tau_{\max}, \frac{(2-\zeta)b_n}{a_n+4b_n/(3\tau_{n-1})}\right\}.
\ee
\ei
  \end{description}
}
\end{subr}
\vskip1mm\hrule\vskip5mm

\begin{rem}\label{rem-tau}
We give the following remarks on Subroutine \ref{subr2}.
\bi
\item[(1)] The constant $\tau_{\max}>0$ serves to guarantee the boundedness of the sequence $\{\tau_n\}$. In practical applications, it can be set as a very large value, similar remarks can be found in \cite[Algorithm 1]{Malitsky2019Golden}.
    Remarkably, this step size hyperparameter $\tau_{\max}$ can be removed entirely when $H(x)=Kx$, see Section \ref{sec:linear-case}.
\item[(2)] Define $\rho:=\frac{3(2-\zeta)}{4}$. The rule \eqref{cond-step} implies $\delta_n=\frac{\tau_{n}}{\tau_{n-1}}\leq\rho$. Thus, the step-size growth rate is implicitly embedded in \eqref{cond-step} and is upper bounded by $\rho$. Moreover, we have $\eta_n\geq 4 - \frac{8}{3}\rho=2\zeta>0$. These facts are used to establish the properties of $\tau_n$ in Lemma \ref{lem_bound1}.
\item[(3)] A small parameter $0<\zeta<\frac{1}{2}$ (as in \cite{Latafat2025Adaptive,jang2026ALiA}) involved guarantees $b_n>0$ and $\eta\geq2\zeta>0$, which is the basis of the convergence analysis. As shown in \eqref{cond-step}, a smaller $\zeta$ yields larger step sizes and a less restrictive step-size growth rate from the result (2) above. Hence, one may choose $\zeta>0$ close to zero.
\ei
\end{rem}

If $b_n=0$ with $n\geq2$, it follows from $\tau_{n-1}>0$, $\delta_{n-1}>0$ and $(2-\zeta)\tau_{n-2}-\tau_{n-1}\geq \frac{2-\zeta}{4}\tau_{n-2}>0$ that $\phi_{n-1}=0$ and $e_{n-1}=0$, and then $\widetilde{y}_{n-1}=y_{n-1}=y_{n-2}$. Following $\phi_{n-1}=0$ gives $\triangle x_n = x_n-x_{n-1}=0$ and $x_{n-1}-z_{n-1}=0$, so $x_n=z_{n-1}$. Finally, it holds
\ben
0= \frac{1}{\tau_{n-1}}\big(z_{n-1} - x_n\big)  &\in& \partial g(x_n) + \nabla s(x_{n-1})+H'(x_{n-1})^\top \widetilde{y}_{n-1}\\
&=& \partial g(x_n) + \nabla s(x_{n})+H'(x_{n})^\top y_{n-1}, \\
0=e_{n-1}&=& H(x_{n-1})-w_{n-1}= H(x_{n})-w_{n-1}\\
0=-\beta\tau_{n-2}e_{n-1}&\in &\partial f(w_{n-1})-y_{n-2} = \partial f(w_{n-1})-y_{n-1},
\een
which imply $(x_n, w_{n-1}, y_{n-1})\in \Omega$ from \eqref{def:Omegas}. When $n=1$, the fact that $b_1=0$ gives $x_1=x_0=z_0$ and $e_0=0$. The proximal optimality condition at $w_0$ yields $y_0\in\partial f(w_0)$, while that at $x_1$ delivers the primal stationarity condition. Hence, the returned point $(x_1, w_{0}, y_{0})$ satisfies \eqref{def:Omegas}.

\subsection{Two roles of the multiplier}\label{subsec:two roles}
This section reveals two roles of the multiplier in Algorithm \ref{algo2}. By decoupling these two roles with $\widetilde{y}_{n}$ and $y_{n}$, we achieve fully adaptive step sizes.

The first multiplier $\widetilde{y}_n$ is a proximal multiplier. From the update of $\widetilde{y}_{n}$ and $w_{n}$ and the Moreau decomposition \eqref{Morean}, we have
\be\label{tilde-y-f}
\widetilde{y}_{n}= \prox_{\beta\tau_{n-1}f^*}(y_{n-1}+\beta\tau_{n-1} H(x_{n})),
\ee
then $\widetilde{y}_{n}\in\dom f^*$. So we have $x\mapsto\langle H(x), \widetilde y_n\rangle$ is convex by Assumption \ref{asmp-linear-y} (i), which is crucial for bounding the item (A2) in the proof of Lemma \ref{lem1}. Moreover,
the local quantity $h_n$ and then $a_n$ in Subroutine \ref{subr2} are evaluated at this multiplier $\widetilde{y}_{n}$,  the step-size update \eqref{cond-step} is built mainly on local quantity $a_n$, to estimate the accepted step size $\tau_n$.

The second multiplier $y_n$ serves as the proximal center to compute $\widetilde{y}_{n+1}$ in \eqref{tilde-y-f}, and it enters the energy function $\mathcal{E}_n(y)$ in Lemma \ref{lem1} that underlies the convergence proof. The update of $y_{n}$ uses the accepted step size $\tau_n$ and gives the identity
\[
 \sum_{n=1}^N\tau_n[H(x_n)-w_n]=(y_N-y_0)/\beta,
\]
which will contribute to establishing the convergence rate in Theorem \ref{thm22}.
These facts explain why the two roles are separated in Algorithm \ref{algo2}.

\begin{proposition}
Let $\{(x_n, w_n, y_n,\tau_n, e_n)\}$ be generated by FulAda-PDA. Then
\[
 \widetilde y_n=y_{n-1}+\beta \tau_{n-1} e_n\in\partial f(w_n),\qquad
 y_n=\widetilde y_n+\beta(\tau_n-\tau_{n-1})e_n .
\]
If $\partial f(w_n)$ is a singleton and $e_n\ne0$, then
$y_n\in\partial f(w_n)$ if and only if $\tau_n=\tau_{n-1}$.
\end{proposition}
\begin{proof}
The optimality condition for the $w_n$-update in \eqref{zw_updating} gives the inclusion. The identity follows by subtracting the two multiplier updates. When the
subdifferential is a singleton, its only element is $\widetilde y_n$, and
$\beta(\tau_n-\tau_{n-1})e_n=0$ is equivalent to $\tau_n=\tau_{n-1}$.
\end{proof}

This proposition asserts that, for a singleton set $\partial f(w_n)$ and $e_n\neq0$, the two roles of the multiplier admit a merger only under $\tau_n=\tau_{n-1}$. This means that, in the singleton setting, a dynamically varying step size is possible only when the two roles are decoupled.

\begin{example}[Loss of dual feasibility after the step-size update]
Take $g(x)=-x/2$, $s=0$, $H(x)=x^2+x/2-3/2$, and
$f=\iota_{(-\infty,0]}$. The feasible interval is $[-3/2,1]$ and the
optimal primal point and multiplier are $x^\star=1$ and $y^\star=1/5$.
Choose $x_0=z_0=0$, $y_0=\widetilde y_0=1$, $\beta=\tau_{-1}=\tau_0=1$,
$\tau_{\max}=2$, and $\zeta=1/4$. Applying FulAda-PDA with  \eqref{zw_updating}--\eqref{cond-step} gives
\[
 h_0=\tfrac12,\quad x_1=0,\quad w_0=w_1=-\tfrac12,\quad
 e_0=e_1=-1,\quad \widetilde y_1=h_1=0 .
\]
Thus $\phi_0=0$, $a_1=1/4$, $b_1=3/4$, and
\[
 \tau_1=\frac{(7/4)(3/4)}{1/4+(4/3)(3/4)}=\frac{21}{20},
 \qquad y_1=-1/20 .
\]
We obtain $\partial f(w_1)=\{0\}$, $\widetilde y_1\in\dom f^*=[0,\infty)$ but $y_1\notin \dom f^*$.
Substituting $y_1$ for $\widetilde y_1$ in the coupling linearization
would require a nonnegative linearization error, whereas
\[
 y_1\,[H(x^\star)-H(x_1)-H'(x_1)(x^\star-x_1)]=-1/20 .
\]
Therefore the two multipliers cannot be combined, and the linearization has to be carried out in terms of $\widetilde y_n$.
\end{example}

\subsection{Convergence analysis}
\label{sec-convergence}
This section establishes convergence of FulAda-PDA (Algorithm \ref{algo2} with Subroutine \ref{subr2}) using properties of the iterate sequence $\{(x_n, z_n, y_n)\}$ and the step-size sequence $\{\tau_n\}$. We first present basic properties of the iterate sequence and then analyze $\{\tau_n\}$.

\begin{lem}\label{lem1}
For any $y\in \bR^p$, it holds that
\ben
2\tau_n J(x_n,w_n, y) + \mathcal{E}_{n+1}(y) \leq \mathcal{E}_n(y) - \mathcal{R}_n,
\een
where
\ben
\mathcal{E}_n(y) &=& 2\|z_n-x^\star\|^2+\frac{1}{\beta}\|y_{n-1}-y\|^2 +\phi_{n-1}+\beta\tau_{n-1}(2\tau_{n-2} -\tau_{n-1})\|e_{n-1}\|^2,\\
\mathcal{R}_n &=& \zeta(\beta\tau_{n-1}\tau_{n-2}\|e_{n-1}\|^2+\phi_{n-1}).
\een
\end{lem}
\begin{proof}
For simplicity, we denote $H_n:=H'(x_n)$. It follows from (\ref{zw_updating}) and Fact  \ref{fact_proj} that
\be
 \tau_{n}\big(g(x_{n+1})-g({x^{\star}})\big)
&\leq & \big\langle x_{n+1}-z_{n} + \tau_{n}\nabla s(x_{n})+\tau_{n}H_n^\top \widetilde{y}_{n}, ~ {x^{\star}}-x_{n+1}\big\rangle \nnb\\
&\leq & \big\langle x_{n+1}-z_{n} +\tau_{n}H_n^\top \widetilde{y}_{n}, ~ {x^{\star}}-x_{n+1}\big\rangle +\tau_{n}\langle\nabla s(x_{n}),x_n-x_{n+1} \rangle \nnb\\
&&+\tau_n(s(x^\star)-s(x_n)), \label{temp_01}\\
\tau_{n-1} \big(g(x_{n})-g(x_{n+1})\big) &\leq & \langle x_{n}-z_{n-1} +\tau_{n-1}\nabla s(x_{n-1})+ \tau_{n-1}H_{n-1}^\top \widetilde{y}_{n-1}, ~ x_{n+1}-x_{n}\rangle, \label{tem1} \\
\tau_n (f(w_{n})-f({w^{\star}}))&\leq & - \tau_n\big\langle y_{n-1}+ \beta \tau_{n-1} (H(x_n)-w_n), ~{w^{\star}}-w_{n} \big\rangle \nonumber\\
&=& - \tau_n\big\langle \widetilde{y}_{n}, ~{w^{\star}}-w_{n} \big\rangle, \label{temp_001}
\ee
where the second inequality in \eqref{temp_01} is from the convexity of $s$,
the equality in \eqref{temp_001} follows from the update of $\widetilde{y}_{n}$.
Multiplying (\ref{tem1}) by $\delta_n = \tau_{n} /\tau_{n-1}$ and using
$x_{n}-z_{n-1} = 2 (x_{n}-z_{n})$, which follows from \eqref{xy_updating}, we obtain
\be\label{temp_02}
\tau_{n}\big(g(x_{n})-g(x_{n+1})\big)\leq\left\langle 2\delta_n(x_{n}-z_{n}) +\tau_{n}\nabla s(x_{n-1})+ \tau_{n}H_{n-1}^\top \widetilde{y}_{n-1}, ~x_{n+1}-x_{n}\right\rangle.
\ee
Summing (\ref{temp_01}), (\ref{temp_001})-(\ref{temp_02}) and adding $\tau_n \langle y, e_n\rangle=\tau_n \langle y, H(x_n)-w_n\rangle$ to both sides, we obtain
\be\label{eq:42}
&&\tau_{n}J(x_n,w_n, y) \nnb\\
&=& \tau_{n}\big((g+s)(x_{n})+f(w_{n})+\langle y, H(x_n)-w_n\rangle-(g+s)({x^{\star}}) - f({w^{\star}})\big)\nnb \\
&\leq& \underbrace{\langle x_{n+1}-z_{n},~  {x^{\star}}-x_{n+1}\rangle+ 2\delta_n\left\langle x_{n}-z_{n}, ~ x_{n+1}- x_{n}\right\rangle}_{(A_1)}\nnb \\
&&+\tau_n\underbrace{(\big\langle H_n^\top\widetilde{y}_{n},\,x^\star-x_{n+1}\big\rangle+\big\langle H_{n-1}^\top \widetilde{y}_{n-1},\,x_{n+1}-x_n\big\rangle-\big\langle\widetilde{y}_{n},\,w^\star-w_n \big\rangle+\big\langle y,\,e_n\big\rangle)}_{(A_2)}\nnb\\
&&+\tau_n\langle \nabla s(x_{n})-\nabla s(x_{n-1}), x_n-x_{n+1}\rangle.
\ee
Firstly, using \eqref{id} we rewrite $(A_1)$ as
\be\label{eq:27}
(A_1) &=& -\frac12\|x_{n+1}-z_n\|^2 -\frac12\|x_{n+1}-x^\star\|^2 + \frac12\|z_n-x^\star\|^2 \nnb\\
&&-\delta_n\|x_n-z_n\|^2 -\delta_n\|x_n-x_{n+1}\|^2 + \delta_n\|z_n-x_{n+1}\|^2.
\ee
Recall that $x_{n+1}=2z_{n+1}-z_n$, we obtain
\be\label{eq:28}
\|x_{n+1}-x^\star\|^2 &=& 2\|z_{n+1}-x^\star\|^2 - \|z_n-x^\star\|^2 + 2\|z_{n+1}-z_n\|^2 \nnb\\
&=& 2\|z_{n+1}-x^\star\|^2 - \|z_n-x^\star\|^2 + \frac12\|x_{n+1}-z_n\|^2,
\ee
where the second equality is due to $z_{n+1}-z_n=\frac12(x_{n+1}-z_n)$.
Substituting \eqref{eq:28} into \eqref{eq:27}, we obtain
\be\label{A-1}
(A_1) &=& -\|z_{n+1}-x^\star\|^2 + \|z_n-x^\star\|^2 -\psi_n,
\ee
where $\psi_n:=\delta_{n}\|x_{n}-z_{n}\|^2 + \Big(\frac34-\delta_{n}\Big)\|z_{n}-x_{n+1}\|^2+\delta_{n}\|\triangle x_{n+1}\|^2$.
Using Fact \ref{fact_uv} with $u=\delta_{n}>0$ and $v=\frac34-\delta_{n}$ so that $u+v=\frac34>0$,
$a=x_{n}-z_{n}$, $b=z_{n}-x_{n+1}$ and noting $x_n-x_{n+1}=a+b$, we obtain
\ben
\delta_{n}\|x_{n}-z_{n}\|^2 + \Big(\frac34-\delta_{n}\Big)\|z_{n}-x_{n+1}\|^2
\geq \delta_{n}\Big(1-\frac{4\delta_{n}}{3}\Big)\|\triangle x_{n+1}\|^2.
\een
Thus, from $\eta_{n}= 4 - \frac{8}{3}\delta_{n}$ we have
\be\label{psi_bound0}
\psi_n&\geq& \delta_{n}\Big(2-\frac{4\delta_{n}}{3}\Big)\|\triangle x_{n+1}\|^2=\frac{\delta_{n}\eta_n}{2}\|\triangle x_{n+1}\|^2.
\ee
Similarly, we can obtain $\delta_{n}\|\triangle x_{n+1}\|^2 + \Big(\frac34-\delta_{n}\Big)\|z_{n}-x_{n+1}\|^2
\geq \delta_{n}\Big(1-\frac{4\delta_{n}}{3}\Big)\|x_{n}-z_n\|^2$ and then $\psi_n\geq \frac{\delta_{n}\eta_n}{2}\|x_{n}-z_n\|^2$. This together with \eqref{psi_bound0} gives
\be\label{psi_bound}
\psi_n&\geq& \frac{\delta_{n}\eta_n}{2}\max\{\|\triangle x_{n+1}\|^2, \|x_{n}-z_n\|^2\}=\phi_n,
\ee
where $\phi_n$ is used in Subroutine \ref{subr2} (i).

Now we upper bound item $(A_2)$ by
\ben
(A_2) &=& \big\langle H_n^\top \widetilde{y}_n,~x^\star-x_n\big\rangle +\big\langle H_n^\top \widetilde{y}_n,~x_n-x_{n+1}\big\rangle + \big\langle H_{n-1}^\top\widetilde{y}_{n-1},\,x_{n+1}-x_n\big\rangle \nnb\\
&& -\langle \widetilde{y}_n,w^\star-w_n\rangle + \langle y,~e_n\rangle\nnb \\
&\leq& \langle H(x^\star),\widetilde{y}_n\rangle - \langle H(x_n),\widetilde{y}_n\rangle +\big\langle H_n^\top \widetilde{y}_n-H_{n-1}^\top \widetilde{y}_{n-1},~x_n-x_{n+1}\big\rangle \nnb\\
&& -\langle \widetilde{y}_n,w^\star-w_n\rangle + \langle y,e_n\rangle,
\een
where the last inequality is due to the convexity of $\langle H(\cdot),y\rangle$ for $y\in \dom f^*$, i.e., $\langle H(x^\star), \widetilde{y}_n \rangle - \langle H(x_n), \widetilde{y}_n \rangle - \langle H_n^\top \widetilde{y}_n,\, x^\star - x_n \rangle \geq 0$ for $\widetilde{y}_n\in \dom f^*$ from Assumption \ref{asmp-linear-y} (i).
Noticing that $H(x^\star)=w^\star$, the upper bound of $(A_2)$ can be simplified as
\ben
(A_2) &\leq& \big\langle H_n^\top \widetilde{y}_n-H_{n-1}^\top \widetilde{y}_{n-1},~x_n-x_{n+1}\big\rangle + \langle y-\widetilde{y}_n, e_n\rangle.
\een
Using $y_n -y_{n-1} = \beta\tau_n e_n$ and $h_n=\nabla_x \Phi(x_n,\widetilde{y}_n)=\nabla s(x_n)+H'(x_n)^\top \widetilde{y}_n$ gives
\be\label{A-4}
&&\tau_n\langle \nabla s(x_{n})-\nabla s(x_{n-1}), x_n-x_{n+1}\rangle +\tau_n(A_2)\nnb\\
&\leq& \tau_n\big\langle h_n-h_{n-1},~x_n-x_{n+1}\big\rangle+ \frac{1}{\beta} \langle y-\widetilde{y}_n,~y_n-y_{n-1}\rangle \nnb \\
&=& \tau_n\big\langle h_n-h_{n-1},~x_n-x_{n+1}\big\rangle+ \frac{1}{\beta} \langle y-y_n,~y_n-y_{n-1}\rangle +\beta\tau_n(\tau_n-\tau_{n-1})\|e_n\|^2 \nnb\\
&=& \frac{1}{2\beta}\Big(\|y_{n-1}-y\|^2 - \|y_n-y\|^2 - \|y_n-y_{n-1}\|^2\Big)+\beta\tau_n(\tau_n-\tau_{n-1})\|e_n\|^2 \nnb\\
&&+\tau_n\big\langle h_n-h_{n-1},~x_n-x_{n+1}\big\rangle \nnb\\
&=&\frac{1}{2\beta}\|y_{n-1}-y\|^2-\frac{1}{2\beta}\|y_n-y\|^2-\beta\tau_n (\tau_{n-1}-\frac{1}{2}\tau_n)\|e_n\|^2+\tau_n\big\langle h_n-h_{n-1},~x_n-x_{n+1}\big\rangle,
\ee
where the last equality follows from  $\frac{1}{\beta}\|y_{n}-y_{n-1}\|^2=\beta\tau_n^2\|e_n\|^2$. Substituting \eqref{A-1}, \eqref{psi_bound} and \eqref{A-4} into \eqref{eq:42},
multiplying by $2$ and rearranging terms, we obtain
\be \label{eq:46}
&&2\tau_{n}J(x_n,w_n, y)+2\|z_{n+1}-x^\star\|^2+\frac{1}{\beta}\|y_n-y\|^2 \nnb\\
&\leq&2\|z_n-x^\star\|^2+\frac{1}{\beta}\|y_{n-1}-y\|^2- \beta\tau_n(2\tau_{n-1}-\tau_n)\|e_n\|^2 -2\phi_n\nnb\\
&&-2\tau_n\big\langle h_n-h_{n-1},~\triangle x_{n+1}\big\rangle.
\ee

\bi
\item Case 1. When $h_n-h_{n-1}=0$, we have $a_n=0$ and $\tau_n\leq\rho\tau_{n-1}$ from Remark \ref{rem-tau} and \eqref{cond-step}. Following $\phi_{n}\geq0$ and $2\tau_{n-2}-\tau_{n-1}\geq \frac{1}{2}\tau_{n-2}>\zeta\tau_{n-2}$ gives
\ben
2\tau_n J(x_n,w_n, y) + \mathcal{E}_{n+1}(y) &\leq & \mathcal{E}_n(y)-\beta\tau_{n-1}(2\tau_{n-2}-\tau_{n-1})\|e_{n-1}\|^2-\phi_n-\phi_{n-1}\\
&\leq & \mathcal{E}_n(y)-\zeta\beta\tau_{n-1}\tau_{n-2}\|e_{n-1}\|^2- \phi_{n-1}\\
&\leq& \mathcal{E}_n(y)-\mathcal{R}_n.
\een

\item Case 2. When $h_n-h_{n-1}\neq0$, it follows from the Cauchy-Schwarz inequality with any $\xi_n>0$ that
\be\label{eq:47}
-2\tau_n\big\langle h_n-h_{n-1},~\triangle x_{n+1}\big\rangle
\leq \tau_n\big(\frac{1}{\xi_n}\|h_n-h_{n-1}\|^2+\xi_n\|\triangle x_{n+1}\|^2\big).
\ee
Here, we set $\xi_n=\frac{\eta_n}{2\tau_{n-1}}$ with $\eta_n\geq 2\zeta>0$. Substituting \eqref{eq:47} into \eqref{eq:46} yields
\ben
&&2\tau_n J(x_n,w_n,y)+2\|z_{n+1}-x^\star\|^2+\frac{1}{\beta}\|y_n-y\|^2\\
&\leq&2\|z_n-x^\star\|^2+\frac{1}{\beta}\|y_{n-1}-y\|^2-\beta\tau_n(2\tau_{n-1} -\tau_n)\|e_n\|^2-2\phi_n\\
&&+\frac{2\tau_n\tau_{n-1}}{\eta_n}\|h_n-h_{n-1}\|^2+\frac{\eta_n}{2} \delta_n\|\triangle x_{n+1}\|^2.
\een
Using the definition of $\mathcal{E}_n$ and $\mathcal{R}_n$ and \eqref{psi_bound} gives
\be\label{tem2}
2\tau_n J(x_n,w_n, y) + \mathcal{E}_{n+1} &\leq& \mathcal{E}_n-\mathcal{R}_n-\beta\tau_{n-1}((2-\zeta)\tau_{n-2}-\tau_{n-1})\|e_{n-1}\|^2 -\phi_n-\phi_{n-1} \nnb\\
&&+\frac{\eta_n\delta_n}{2}\|\triangle x_{n+1}\|^2
+\frac{2\tau_n\tau_{n-1}}{\eta_n} a_n+\zeta \phi_{n-1} \nnb \\
&\leq& \mathcal{E}_n-\mathcal{R}_n-\tau_{n-1}b_n+\frac{2\tau_n\tau_{n-1}}{\eta_n} a_n.
\ee
By the computation of $\tau_n$ in \eqref{cond-step}, we obtain
$\tau_na_n\leq( 2-\frac{4\tau_n}{3\tau_{n-1}}-\zeta)b_n
\leq\frac{\eta_{n}}{2}b_n$.
This together with \eqref{tem2} completes the proof.
\ei
\end{proof}

By Lemma \ref{lem1}, the sequence $\{(x_n,z_n,y_n)\}$ generated by FulAda-PDA is bounded, as shown in Lemma \ref{lem-en-1}.
Using this boundedness of $\{(x_n, z_n, y_n)\}$, we next establish the boundedness of $\{\widetilde{y}_n\}$ and several important properties of the step-size sequence $\{\tau_n\}$.

\begin{lem}\label{lem-en-1}
Let $\{(x_n, z_n, y_n,\tau_n, e_n)\}$ be generated by FulAda-PDA. Then, it holds
\bi
\item[(i)] sequence $\{(x_n, z_n, y_n)\}$ is bounded;
\item[(ii)] $\tau_{n-1}^2\|e_n\|^2$ can be upper bounded by
$$\tau_{n-1}^2\|e_n\|^2\leq \tau_{n-2}^2 (15 \|e_{n-1}\|^2+9L_{yx}^2\|\triangle x_{n}\|^2);$$
\item[(iii)] sequence $\{\widetilde{y}_n\}$ is bounded.
\ei
\end{lem}
\begin{proof} (i) Since $J(x_n,w_n,{y^{\star}})\geq 0$, $\mathcal{R}_n\geq0$ and $\phi_n\geq \frac{\delta_{n}\eta_n}{2}\|\triangle x_{n+1}\|^2\geq0$ from \eqref{psi_bound}, Lemma \ref{lem1} implies that
\ben
2\|z_n-x^\star\|^2+\frac{1}{\beta}\|y_{n-1}-y^{\star}\|^2
&\leq& \mathcal{E}_{n}(y^{\star})\leq \mathcal{E}_{n-1}(y^{\star})\leq \cdots \leq \mathcal{E}_{1}(y^{\star})<+\infty,
\een
so $\{(z_n, y_n)\}$ is bounded. This together with $x_n = 2z_n-z_{n-1}$ gives $\{x_n\}$ is bounded as well.

(ii) At the $(n-1)$-th iteration, following \eqref{tilde-y-f} gives
\be\label{tilde-y-f1}
\widetilde{y}_{n-1}= \left\{\ba{ccc}\prox_{\beta\tau_{n-2}f^*}(y_{n-2}+\beta\tau_{n-2} H(x_{n-1})), & &n\geq 2,\\
y_0,& &n=1.\ea\right.
\ee
For the case of $n\geq2$, using the first-order optimality condition of \eqref{tilde-y-f1} and multiplying both sides by $\delta_{n-1}$ yields
\ben
\delta_{n-1}\widetilde{y}_{n-1}+\beta\tau_{n-1}\partial f^*(\widetilde{y}_{n-1})&\ni& \delta_{n-1}y_{n-2}+\beta\tau_{n-1} H(x_{n-1}),
\een
adding $(1-\delta_{n-1})\widetilde{y}_{n-1}$ to both sides gives
\ben
\widetilde{y}_{n-1}+\beta\tau_{n-1}\partial f^*(\widetilde{y}_{n-1})&\ni& (1-\delta_{n-1})\widetilde{y}_{n-1}+ \delta_{n-1}y_{n-2}+\beta\tau_{n-1} H(x_{n-1})\\
&=&\widetilde{y}_{n-1}- \beta\tau_{n-1}e_{n-1}+\beta\tau_{n-1} H(x_{n-1}).
\een
This implies from $\widetilde{y}_{n-1}=y_{n-1}-\beta(\tau_{n-1}-\tau_{n-2})e_{n-1}$ that
\ben
y_{n-1}&=& \prox_{\beta\tau_{n-1}f^*}(\widetilde{y}_{n-1}- \beta\tau_{n-1}e_{n-1}+\beta\tau_{n-1} H(x_{n-1}))+\beta(\tau_{n-1}-\tau_{n-2})e_{n-1}.
\een
Noticing $\widetilde{y}_n=\prox_{\beta\tau_{n-1}f^*}(y_{n-1}+\beta\tau_{n-1} H(x_{n}))$ and the nonexpansiveness of $\prox_{\beta\tau_{n-1}f^*}$, we obtain
\be\label{ineq-en-1}
\beta\tau_{n-1}\|e_n\|&=&\|\widetilde{y}_n-y_{n-1}\| \nnb\\
&\leq & \|y_{n-1}-\widetilde{y}_{n-1}+ \beta\tau_{n-1}e_{n-1}\|+\beta|\tau_{n-1}-\tau_{n-2}|\|e_{n-1}\| \nnb\\ &&+\beta\tau_{n-1}\|H(x_{n})-H(x_{n-1})\|.
\ee
Using $\widetilde{y}_{n-1}=y_{n-1}-\beta(\tau_{n-1}-\tau_{n-2})e_{n-1}$ again and combining the terms, we have
\ben
y_{n-1}-\widetilde{y}_{n-1}+ \beta\tau_{n-1}e_{n-1}
=\beta(2\tau_{n-1}-\tau_{n-2})e_{n-1}.
\een
Substituting into \eqref{ineq-en-1} and dividing by $\beta$ yields
\ben
\tau_{n-1}\|e_n\|
\leq  |2\tau_{n-1}-\tau_{n-2}|\|e_{n-1}\|+|\tau_{n-1}-\tau_{n-2}|\|e_{n-1}\|
+\tau_{n-1}\|H(x_{n})-H(x_{n-1})\|.
\een
It follows from $\tau_{n-1}\leq \rho\tau_{n-2}<\frac{3}{2}\tau_{n-2}$ that
$|2\tau_{n-1}-\tau_{n-2}|\leq 2\tau_{n-2}$ and $|\tau_{n-1}-\tau_{n-2}|\leq \tau_{n-2}$.
Finally, using Jensen's inequality, the boundedness of $\{(x_n, z_n, y_n)\}$ from result (i) above, Assumption \ref{asmp-0} and $(3/2)^2\leq3$ gives
\ben
\tau_{n-1}^2\|e_n\|^2
&\leq& 3( |2\tau_{n-1}-\tau_{n-2}|^2\|e_{n-1}\|^2+|\tau_{n-1}-\tau_{n-2}|^2\|e_{n-1}\|^2
+\tau_{n-1}^2\|H(x_{n})-H(x_{n-1})\|^2)\\
&\leq& 3( 4\tau_{n-2}^2\|e_{n-1}\|^2+\tau_{n-2}^2\|e_{n-1}\|^2
+(3/2)^2\tau_{n-2}^2\|H(x_{n})-H(x_{n-1})\|^2)\\
&\leq& \tau_{n-2}^2 (15\|e_{n-1}\|^2
+9L_{yx}^2\|\triangle x_{n}\|^2).
\een

For the case of $n=1$, using $w_{0} = \prox_{ f/(\beta\tau_{0})}\big(y_{0}/(\beta\tau_{0}) + H(x_{0})\big)$ and the Moreau decomposition gives $y_0=\prox_{\beta\tau_{0}f^*}(y_{0}+\beta\tau_{0} H(x_{0}))-\beta\tau_0 e_0.$ Thus, we have
\ben
\beta\tau_{0}\|e_1\|&=&\|\widetilde{y}_1-y_{0}\| \\
&= & \|\prox_{\beta\tau_{0}f^*}(y_{0}+\beta\tau_{0} H(x_{1}))-\prox_{\beta\tau_{0}f^*}(y_{0}+\beta\tau_{0} H(x_{0}))+\beta\tau_0 e_0\|\\
&\leq&\beta\tau_{0}(\|H(x_{1})-H(x_{0})\|+\|e_0\|)\\
&\leq&\beta\tau_{-1}(L_{yx}\|\triangle x_{1}\|+\|e_0\|),
\een
which implies $\tau_{0}^2\|e_1\|^2\leq \tau_{-1}^2(2L_{yx}^2\|\triangle x_{1}\|^2+2\|e_0\|^2)\leq \tau_{-1}^2(15\|e_0\|^2 +9L_{yx}^2\|\triangle x_{1}\|^2)$.

(iii) By the boundedness of \(\{(x_n,z_n,y_n)\}\) obtained from Lemma~\ref{lem-en-1} (i), we set
\[
R_y:=\sup_{n\geq0}\|y_n-y^\star\|<+\infty,
\qquad
R_x:=\sup_{n\geq1}\|x_n\|<+\infty.
\]
By the local Lipschitz continuity of \(H\) on bounded sets, there exists \(R_H>0\) such that $\|H(x_n)\|\leq R_H$ for all $n\geq1$. Set $v_n:=y_{n-1}+\beta\tau_{n-1}H(x_n)$. Since $0<\tau_{n-1}\leq\tau_{\max}$, it holds
\[
\|v_n-y^\star\|
\leq\|y_{n-1}-y^\star\|+\beta\tau_{n-1}\|H(x_n)\|\leq
R_y+\beta\tau_{\max}R_H.
\]
The first-order optimality condition of \eqref{tilde-y-f} gives $\frac{v_n-\widetilde y_n}{\beta\tau_{n-1}}\in\partial f^*(\widetilde y_n)$. Recall \(w^\star\in\partial f^*(y^\star)\),
using monotonicity of \(\partial f^*\) gives
\[
\left\langle
\frac{v_n-\widetilde y_n}{\beta\tau_{n-1}}-w^\star,\,
\widetilde y_n-y^\star
\right\rangle\geq0,
\]
which implies
\[
\|\widetilde y_n-y^\star\|^2
\leq
\left\langle
v_n-y^\star-\beta\tau_{n-1}w^\star,\,
\widetilde y_n-y^\star
\right\rangle
\leq
\|\widetilde y_n-y^\star\|
\left(
\|v_n-y^\star\|+\beta\tau_{n-1}\|w^\star\|
\right).
\]
Consequently, we have $\|\widetilde y_n-y^\star\|=0$ or $\|\widetilde y_n-y^\star\|\leq R_y+\beta\tau_{\max}\left(R_H+\|w^\star\|\right)$ when $\|\widetilde y_n-y^\star\|\neq0$.
This proves the asserted bound.
\end{proof}

If $\tau_n=\tau_{\max}$, it is bounded. In what follows, we consider the case of $\tau_n=\frac{(2-\zeta)b_n}{a_n+4b_n/(3\tau_{n-1})}$ and investigate the properties of $\tau_n$ under two options. We call the first option when $a_n\leq \frac{\zeta b_n}{3\tau_{n-1}}$, then we deduce $\tau_n\geq \rho_1\tau_{n-1}$ with $\rho_1:=\frac{3(2-\zeta)}{4+\zeta}>1$ (due to $\zeta<1/2$); we call the second option otherwise, i.e., $a_n> \frac{\zeta b_n}{3\tau_{n-1}}$, and have $\frac{\tau_n}{\tau_{n-1}}<\rho_1$. In the sequel, we explore the properties of $\tau_n$ when the second option is active.

\begin{lem}\label{lem_bound1}
(i) For the second option, there exists a constant $C_1>0$ such that $\tau_n\geq C_1/\tau_{\max}^3$.
(ii) For all $n\geq 1$, it holds $\tau_{n}\geq \underline{\tau}:=\min\{\tau_0, C_1/\tau_{\max}^3\}$, so $\delta_{n} \geq \underline{\delta}=\underline{\tau}/\tau_{\max}$.
\end{lem}
\begin{proof}
(i) From the updates of $\widetilde{y}_n$ and $y_n$, we have $\widetilde{y}_n=\widetilde{y}_{n-1}+\beta (\tau_{n-1} e_n+(\tau_{n-1}-\tau_{n-2}) e_{n-1})$. Following $|\tau_{n-1}-\tau_{n-2}|\leq \tau_{n-2}$ and \eqref{id2} gives
\be\label{upper_bound_yy}
\|\widetilde{y}_n-\widetilde{y}_{n-1}\|^2=\beta^2 \|\tau_{n-1} e_n+(\tau_{n-1}-\tau_{n-2}) e_{n-1}\|^2\leq 2\beta^2 (\tau_{n-1}^2 \|e_n\|^2+\tau_{n-2}^2 \|e_{n-1}\|^2).
\ee
This together with Assumption \ref{asmp-0} and the boundedness of $\{(x_n, \widetilde{y}_n)\}$ from Lemma \ref{lem-en-1} gives
 \be\label{bound-Hy}
 a_n&=&\|h_n-h_{n-1}\|^2 \nnb\\
 &\leq & 2 (\|\nabla s(x_n) -\nabla s(x_{n-1})\|^2+\|H_n^\top \widetilde{y}_{n}-H_{n-1}^\top \widetilde{y}_{n-1}\|^2) \nnb\\
&\leq & 2 (L_{s}^2\|\triangle x_n\|^2+2(L_{xx}^2\|\triangle x_n\|^2+L_{xy}^2\|\widetilde{y}_n-\widetilde{y}_{n-1}\|^2))\nnb\\
&\leq & (2 L_{s}^2+4L_{xx}^2)\|\triangle x_n\|^2+8L_{xy}^2\beta^2 (\tau_{n-1}^2 \|e_n\|^2+\tau_{n-2}^2 \|e_{n-1}\|^2),
 \ee
 where the second inequality is obtained by \eqref{id2} and the last follows from \eqref{upper_bound_yy}.
Recall the upper bound of $\tau_{n-1}^2 \|e_n\|^2$ in Lemma \ref{lem-en-1}, following \eqref{bound-Hy} gives
\be\label{an-upper-bound}
a_n&\leq& (2 L_{s}^2+4L_{xx}^2)\|\triangle x_n\|^2+8L_{xy}^2\beta^2 (16\tau_{n-2}^2 \|e_{n-1}\|^2+9\tau_{n-2}^2L_{yx}^2\|\triangle x_{n}\|^2) \nnb\\
&=& (2 L_{s}^2+4L_{xx}^2+72\beta^2 L_{xy}^2L_{yx}^2\tau_{n-2}^2)\|\triangle x_n\|^2+128\beta^2 L_{xy}^2 \tau_{n-2}^2 \|e_{n-1}\|^2.
\ee
Now, we give a lower bound to $b_n$. It follows from $(2-\zeta)\tau_{n-2}-\tau_{n-1}\geq (\frac{1}{2}-\frac{5\zeta}{8})\tau_{n-2}\geq \frac{1}{6}\tau_{n-2}$ due to $\tau_{n-1}\leq \frac{3(2-\zeta)}{4}\tau_{n-2}$ and $\zeta<1/2$, \eqref{psi_bound0} and $\eta_n\geq 2\zeta>0$ that
\be\label{bn-lower-bound}
b_n &\geq& \frac{(1-\zeta)\eta_{n-1}}{2\tau_{n-2}}\|\triangle x_{n}\|^2+\frac{1}{6} \beta\tau_{n-2}\|e_{n-1}\|^2\geq \frac{\zeta}{2\tau_{n-2}}\|\triangle x_{n}\|^2+\frac{1}{6} \beta\tau_{n-2}\|e_{n-1}\|^2.
\ee
Under the second option, using $\frac{\tau_n}{\tau_{n-1}}<\rho_1$ gives
\ben
\tau_n =\frac{(2-\frac{4\tau_n}{3\tau_{n-1}}-\zeta)b_n}{a_n}\geq \frac{\theta b_n}{a_n}~~ \mbox{with}~~\theta = \frac{\zeta(2-\zeta)}{4+\zeta}>0.
\een
Recalling Fact \ref{fact_mediant} (i), \eqref{an-upper-bound} and \eqref{bn-lower-bound}, it holds
\be\label{result-tau}
\tau_n\tau_{n-2}(4 L_{s}^2+8L_{xx}^2+144\beta^2 L_{xy}^2L_{yx}^2\tau_{n-2}^2)\geq \zeta\theta~~ \mbox{or} ~~768 \tau_n \tau_{n-2}\beta L_{xy}^2\geq \theta.
\ee
Let $C_1:=\min\{\frac{\zeta\theta}{8L_{s}^2+16L_{xx}^2}, \frac{\zeta\theta}{288\beta^2 L_{xy}^2L_{yx}^2}, \frac{\theta}{768\beta L_{xy}^2}\}$, we obtain from \eqref{result-tau} that
\ben
\tau_n\tau_{n-2}\geq C_1~~ \mbox{or} ~~\tau_n\tau_{n-2}^3 \geq C_1.
\een
Hence, from $\tau_{\max}>1$ and $\tau_n\leq \tau_{\max}$ for all $n\geq 1$ we can obtain $\tau_n \geq C_1/\tau_{\max}^3$ for the second option.

(ii) Considering all the three cases: $\tau_n = \tau_{\max}$, $\tau_n\geq \rho_1\tau_{n-1}$ with $\rho_1=\frac{3(2-\zeta)}{4+\zeta}>1$ for the first option, or $\tau_n \geq C_1/\tau_{\max}^3$ for the second option, result (ii) holds directly.
\end{proof}

The first branch $\tau_n\tau_{n-2}\geq C_1$, combined with $\tau_{n-2}\leq\tau_{\max}$, yields only $\tau_n\geq C_1/\tau_{\max}$. The factor $\tau_{\max}^3$ is produced exclusively by the cubic branch $\tau_n\tau_{n-2}^3\geq C_1$. The latter is selected when $a_n$ is dominated by the term $72\beta^2L_{xy}^2L_{yx}^2\tau_{n-2}^2\|\triangle x_n\|^2$ in \eqref{an-upper-bound}, i.e., in the genuinely nonlinear regime of $H$. Thus it is the nonlinearity of $H$ that degrades the safe guard, and the bound is far from being active in the experiments reported in Section \ref{sec:num}.

Now, we are ready to establish global iterate convergence and $\cO(1/N)$ ergodic sublinear convergence rate of FulAda-PDA.

\begin{thm}[Global convergence]\label{thm12}
$\{(z_{n}, y_n): n\geq 1\}$ converges to a solution of (\ref{saddle_point}).
\end{thm}
\begin{proof}
Since $J(x_n,w_n,{y^{\star}})\geq 0$, it follows from Lemma \ref{lem1} that $\mathcal{E}_{n+1}(y^{\star})\leq \mathcal{E}_{n}(y^{\star})-\mathcal{R}_n$.
Hence, by the definition of $\mathcal{R}_n$ and Lemma \ref{lem_bound1}, we have
\begin{eqnarray}\label{lim-1}
 \zeta\sum_{n=1}^\infty \left(\beta \underline{\tau}^2\|e_{n-1}\|^2 + \phi_{n-1}\right) \leq \sum_{n=1}^\infty \mathcal{R}_n < \infty.
\end{eqnarray}
This implies from $\delta_n\geq \underline{\delta}>0$ and the definition of $\phi_n$ that
\be\label{limit_xz}
\lim\limits_{n\rightarrow\infty}\|e_{n}\|=0,~~ \lim\limits_{n\rightarrow\infty}\|x_{n+1}-x_{n}\|=0~~\mbox{and}~~ \lim\limits_{n\rightarrow\infty}\|x_{n}-z_{n}\|=0,
\ee
so $\lim\limits_{n\rightarrow\infty}\|\widetilde{y}_{n}-y_{n-1}\| =\lim\limits_{n\rightarrow\infty}\|y_{n}-y_{n-1}\|=0$.

Recall the boundedness of $\{(x_n,z_n,y_n)\}$ from Lemma \ref{lem-en-1}, there exist a subsequence $\{n_j: j\geq 1\}$ of $\{n: n\geq 1\}$ and a point $(x^*,y^*)$ such that
$\lim\limits_{j\rightarrow\infty} z_{n_j} = x^*$ and $\lim\limits_{j\rightarrow\infty} y_{n_j-1}=y^*$.
Using \eqref{limit_xz} gives $\lim_{j \to \infty} x_{n_j+1} = \lim_{j \to \infty} x_{n_j}=x^*$. It follows from $\lim\limits_{j\rightarrow\infty}\|\widetilde{y}_{n_j}-y_{n_j-1}\|=0$ that
$\lim_{j \to \infty}\widetilde{y}_{n_j}=y^*$. Then $w^*:=\lim\limits_{j\rightarrow\infty} w_{n_j}$ satisfies $w^*= \lim\limits_{j\rightarrow\infty} (H(x_{n_j})-e_{n_j})=H(x^*)$ from $\lim\limits_{j\rightarrow\infty} \|e_{n_j}\|=0$ and the continuity of $H$ from Assumption \ref{asmp-0}.

Similar to \eqref{temp_01} and \eqref{temp_001}, for any $(x,w)$, we have
\begin{equation} \label{sub-optmal}
\left\{\ba{l}
\tau_{n_j} (g(x_{n_j+1})-g(x))
\leq  \langle x_{n_j+1}-z_{n_j} +\tau_{n_j} \nabla s(x_{n_j})+ \tau_{n_j} H'(x_{n_j})^\top \widetilde{y}_{n_j}, ~ x-x_{n_j+1} \rangle, \\
f(w_{n_j})-f(w)\leq  - \big\langle \widetilde{y}_{n_j}, ~w-w_{n_j} \big\rangle.
\ea
\right.
\end{equation}
Then, dividing both sides of the first inequality in \eqref{sub-optmal} by $\tau_{n_j} \geq \underline{\tau} > 0$, and using Assumption \ref{asmp-0} and the closedness (and hence lower semicontinuity) of $g$ and $f$, we let $j\rightarrow\infty$ and obtain
\begin{equation} \label{thm12-1}
g(x^*)-g(x)\leq  \langle \nabla s(x^*)+H'(x^*)^\top y^*, ~ x-x^* \rangle \text{~~and~~} f(w^*)-f(w)\leq  - \big\langle y^*, ~w-w^* \big\rangle.
\end{equation}
Since \eqref{thm12-1} holds for any $(x, w)\in \R^q\times \R^p$, we have $-\nabla s(x^*)-H'(x^*)^\top y^*\in \partial g(x^*)$ and $y^* \in \partial f(w^*)$. Recalling that $H(x^*)=w^*$, we obtain $(x^*, w^*, y^*)\in \Omega$.

Note that Lemma \ref{lem1} holds for any ${y^{\star}}$ such that $({x^{\star}},{w^{\star}},{y^{\star}})\in \Omega$.
Therefore, one can replace ${x^{\star}}$ by $x^*$ and set $y=y^*$ in the definition of $\mathcal{E}_{n+1}(y)$.
Consequently, $\lim_{j\rightarrow\infty} \mathcal{E}_{n_j+1}(y^*) = 0$ because
$\lim_{j\rightarrow\infty} z_{n_j+1} = \lim_{j\rightarrow\infty}\frac{1}{2}(x_{n_j+1}+z_{n_j})=x^*$, $\lim_{j\rightarrow\infty} y_{n_j} = \lim_{j\rightarrow\infty} y_{n_j-1}=y^*$, $\lim_{j\rightarrow\infty} e_{n_j}=0$ and $\lim_{j\rightarrow\infty} \phi_{n_j} = 0$ from \eqref{limit_xz}.
Since $\{\mathcal{E}_{n}(y^*)\}$ is nonincreasing, it follows that $\lim_{n\rightarrow\infty} \mathcal{E}_n(y^*) = 0$. Therefore,
$\lim_{n\rightarrow\infty}(z_{n},y_{n}) = (x^*,y^*)$.
This completes the proof.
\end{proof}

\begin{thm}[Sublinear convergence rate]\label{thm22}
For any $N\geq 1$, define the weighted average of objective function values and constraint residual vectors by
\ben
{\hat \Psi}_N =\frac{1}{s_N}\sum_{n=1}^N  \tau_n \Psi(x_n, w_n)
,~~ {\hat {\mathcal{H}}}_N=\frac{1}{s_N}\sum_{n=1}^N \tau_n[H(x_n)-w_n],
\een
and
\be\label{definition_XY}
{\hat x}_N =\frac{1}{s_N}\sum_{n=1}^N\tau_n x_n
,~~
{\hat w}_N=\frac{1}{s_N} \sum_{n=1}^N\tau_n w_n,~~~~w_N^{\rm out}=H(\hat x_N)-\hat{\mathcal{H}}_N,
\ee
with $s_N=\sum_{n=1}^N\tau_n$.
\bi
\item[(i)] Fix $(x^\star,w^\star,y^\star)\in \Omega$, for any
$c_1>0$ with $c_1\ge2\|y^\star\|$. There exists a constant $C> 0$ such that for any $N\geq 1$ we have
\ben
|\hat{\Psi}_N-\Psi^{\star}| \leq C/N
\text{~~and~~}
\|{\hat {\mathcal{H}}}_N\| \leq   2C/(c_1N).
\een
\item[(ii)] With the constants $C$ and $c_1$ of part (i), for every $N\ge1$ we have
\[
 |\Psi(\hat x_N,w_N^{\rm out})-\Psi^\star|\le C/N,
 \qquad
 \|H(\hat x_N)-w_N^{\rm out}\|\le 2C/(c_1N).
\]
The same objective bound holds for $\Psi(\hat x_N,\hat w_N)$.
\ei
\end{thm}
\begin{proof}
Recall that $\mathcal{E}_n(y)$ and $\mathcal{R}_n$  are nonnegative. For any $y\in \bR^p$, Lemma \ref{lem1} implies that
$2 \tau_n J(x_n,w_n,y)\leq \mathcal{E}_{n}(y) - \mathcal{E}_{n+1}(y)$, a sum of which over
$n = 1, \ldots, N$ yields
\be
 2\sum_{n=1}^N  \tau_n  J(x_n,w_n,y) \leq \mathcal{E}_1(y) - \mathcal{E}_{N+1}(y) \leq
 \mathcal{E}_1(y).
\label{thm2-1}
\ee

(i) Combining \eqref{thm2-1} and the definition  of $J(\cdot)$ in \eqref{def:Js}, we obtain
\be\label{ineq_them3.20}
\hat{\Psi}_N-\Psi^{\star} +\langle y, \hat{\mathcal{H}}_N\rangle\leq \mathcal{E}_1(y) / (2s_N).
\ee
By $\tau_n\geq \underline{\tau}$ in Lemma~\ref{lem_bound1}, we have $s_N = \sum_{n=1}^N\tau_n \geq \underline{\tau} N$. By
taking the maximum of both sides of \eqref{ineq_them3.20} over $\|y\|\leq c_1$ and defining $C= \sup_{y} \{\mathcal{E}_1(y): \,  \|y\|\leq c_1\} / (2\underline{\tau}) > 0$, we obtain
\be\label{key-result0}
\hat{\Psi}_N-\Psi^{\star}+c_1\|\hat{\mathcal{H}}_N\|\leq C/N,
\ee
which implies $\hat{\Psi}_N-\Psi({x^{\star}},{w^{\star}})\leq C/N$.
Furthermore, since ${\cal L}({x^{\star}},{w^{\star}},{y^{\star}}) \leq {\cal L}( x_n, w_n,{y^{\star}})$ for all $n\geq 1$, $H({x^{\star}}) = {w^{\star}}$ and $\|{y^{\star}}\| \leq c_1/2$, we have
\begin{eqnarray}\label{jy-50}
\Psi^{\star}-\hat{\Psi}_N&\leq&\langle {y^{\star}}, \hat{\mathcal{H}}_N\rangle
 \leq (c_1/2)\|\hat{\mathcal{H}}_N\|,
\end{eqnarray}
which together with \eqref{key-result0} implies
\begin{eqnarray*}
c_1\|\hat{\mathcal{H}}_N\|&\leq& \Psi^{\star} - \hat{\Psi}_N+  C / N
\leq  (c_1/2)\|\hat{\mathcal{H}}_N\|+  C / N.
\end{eqnarray*}
As a result, we derive $\|\hat{\mathcal{H}}_N\|\leq 2C/(c_1N)$. It then follows from \eqref{jy-50} that
$\Psi^{\star}-\hat{\Psi}_N\leq C/N$, and thus
$|\hat{\Psi}_N-\Psi^{\star}| \leq C/N$.

(ii) For every $y\in\dom f^*$, definition of $w_N^{\rm out}$ in \eqref{definition_XY} and convexity of
$\langle H(\cdot), y\rangle$ gives
\[
\langle y, w_N^{\rm out}-\hat w_N\rangle
 =\left\langle y, H(\hat x_N)-\frac{1}{s_N}\sum_{n=1}^N \tau_n H(x_n)\right\rangle\le0.
\]
This implies $\langle y, w_N^{\rm out}\rangle -f^*(y)\leq \langle y, \hat w_N\rangle-f^*(y)$ for any $y\in\dom f^*$. Then, taking the supremum over $y\in\dom f^*$ and using the Fenchel representation of $f$ yields $f(w_N^{\rm out})\le f(\hat w_N)$. The right-hand side is finite: by Step 1 of Algorithm \ref{algo2}, $w_n$ is a proximal point of $f$, hence $w_n\in\dom f$ for every $n$, while $\dom f$ is convex; consequently the convex combination $\hat w_N$ belongs to $\dom f$ and $f(\hat w_N)<\infty$. Therefore $f(w_N^{\rm out})<\infty$ as well, which is precisely the finiteness used in the corollary below to conclude $w_N^{\rm out}\in-\mathcal K$. Using the saddle-point
inequality $\Psi^\star=\mathcal{L}(x^\star, w^\star, y^\star)\leq \mathcal{L}(\hat x_N,w_N^{\rm out}, y^\star)$, the definition of $w_N^{\rm out}$, and convexity of $\Psi$
in this order gives
\[
 \Psi^\star-\langle y^\star, \hat{\mathcal{H}}_N\rangle
 \le\Psi(\hat x_N,w_N^{\rm out})
 \le\Psi(\hat x_N,\hat w_N)\le\hat\Psi_N.
\]
Part (i) bounds the right endpoint by $\Psi^\star+C/N$ and the left
endpoint from below by $\Psi^\star-C/N$. The feasibility estimate follows
from $H(\hat x_N)-w_N^{\rm out}=\hat{\mathcal{H}}_N$.
\end{proof}

\begin{corollary}[Convergence rate for problem \eqref{cone}]
For the problem \eqref{cone} with nonlinear conic constraints, let $f(w)=\iota_{-\mathcal K}(w)$ and $F(x)=g(x)+s(x)$. For the same constants $C$ and $c_1$ as in Theorem \ref{thm22}, we obtain
\[
 |F(\hat x_N)-F(x^\star)|\le C/N,\qquad
 \dist(H(\hat x_N),-\mathcal K)\le 2C/(c_1N),
\]
where $\dist(x, -\mathcal K) := \inf_{y\in -\mathcal K} \|x-y\|$ is the Euclidean distance from $x$ to $-\mathcal K$.
\end{corollary}
\begin{proof}
Finiteness of $f(w_N^{\rm out})$ implies $w_N^{\rm out}\in-\mathcal K$.
The corrected-output bounds now give both assertions.
\end{proof}

\section{Fully adaptive PDA for special case of $H(x)=Kx$}
\label{sec:linear-case}
This section is devoted to a simple version of Subroutine \ref{subr2} for solving the special case of $H(x)=Kx$. Under this setting, we have $H'(x)^\top y=K^\top y$ and the maximum step size hyperparameter $\tau_{\max}$ in Subroutine \ref{subr2} can be removed.

For this linear case, let $L_{K}:= \|K\|$.
After removing $\tau_{\max}$ in Subroutine \ref{subr2}, step size $\tau_n$ can be computed directly by
\be\label{cond-step-linear}
\tau_n=\frac{(2-\zeta)b_n}{a_n+4b_n/(3\tau_{n-1})},
\ee
which is the parallel sum of two candidate step sizes $u_n=\frac{(2-\zeta)b_n}{a_n}$ and $v_n=\frac{3(2-\zeta)}{4}\tau_{n-1}$ due to $\tau_n=\frac{u_n v_n}{u_n+v_n}$.

As for general cases, we can obtain the results shown in Lemmas \ref{lem1} and \ref{lem-en-1} (i) and (ii). However, we can not obtain the boundedness of sequence $\{\widetilde{y}_n\}$, since it depends on the uniform upper bound $\tau_{\max}$ of $\tau_n$. Therefore, in the scenario where step sizes admit no upper bound, deeper investigation into their properties is necessary to obtain the convergence of the associated algorithm.

\begin{rem}[Subsequence property of \(\tilde y_n\) without \(\tau_{\max}\) when $H(x)=Kx$]\label{rem:subseq_tilde_y}
Although the full sequence $\{\tilde y_n\}$ may not be uniformly bounded without $\tau_{\max}$, our subsequent convergence analysis for Theorem \ref{thm12-linear}
does not require uniform boundedness of the entire sequence $\{\tilde y_n\}$.
Instead, it suffices to extract a bounded convergent subsequence $\{\tilde y_{n_j}\}$.
Combining the boundedness of $\{(x_n,z_n,y_n)\}$ (Lemma \ref{lem-en-1} (i), which holds independent of $\tau_{\max}$) and the properties of step sizes from Lemma \ref{lem_tau_bound}, we will construct such a subsequence in the proof of Theorem \ref{thm12-linear}.
\end{rem}

Here, we still consider two options to explore the properties of $\tau_n$. The first option is when $a_n\leq \frac{\zeta b_n}{3\tau_{n-1}}$, and the second option is for otherwise.

\begin{lem}\label{lem_bound-linear}
For the second option, there exists a constant $C_1>0$ such that $\tau_n\tau_{n-2}\geq C_1$ or $\tau_n\tau_{n-2}^3 \geq C_1$, and then $\tau_{n-2} + \tau_n \geq \min\{C_1^{1/2},C_1^{1/4}\}$.
\end{lem}
\begin{proof}
Similarly as in the proof of Lemma \ref{lem_bound1}, we can obtain \eqref{upper_bound_yy}.
This together with $\|K\|= L_{K}$ and the boundedness of $\{x_n\}$ gives
\be\label{bound-Hy-linear}
 a_n&=&\|h_n-h_{n-1}\|^2 \nnb\\
 &\leq & 2 (\|\nabla s(x_n) -\nabla s(x_{n-1})\|^2+\|K^\top \widetilde{y}_{n}-K^\top \widetilde{y}_{n-1}\|^2) \nnb\\
&\leq & 2 (L_{s}^2\|\triangle x_n\|^2+L_{K}^2\|\widetilde{y}_n-\widetilde{y}_{n-1}\|^2)\nnb\\
&\leq & 2 L_{s}^2\|\triangle x_n\|^2+4L_{K}^2\beta^2 (\tau_{n-1}^2 \|e_n\|^2+\tau_{n-2}^2 \|e_{n-1}\|^2),
 \ee
where the last follows from \eqref{upper_bound_yy}.
Recall the upper bound of $\tau_{n-1}^2 \|e_n\|^2$ in Lemma \ref{lem-en-1}, following \eqref{bound-Hy-linear} gives
\be\label{an-upper-bound-linear}
a_n&\leq&2 L_{s}^2\|\triangle x_n\|^2+4L_{K}^2\beta^2 (16\tau_{n-2}^2 \|e_{n-1}\|^2+9\tau_{n-2}^2L_{K}^2\|\triangle x_{n}\|^2) \nnb\\
&=& (2 L_{s}^2+36\beta^2 L_{K}^4\tau_{n-2}^2)\|\triangle x_n\|^2+64\beta^2 L_{K}^2 \tau_{n-2}^2 \|e_{n-1}\|^2.
\ee
Using \eqref{bn-lower-bound}, \eqref{an-upper-bound-linear} and
$\tau_n =(2-\frac{4\tau_n}{3\tau_{n-1}}-\zeta)b_n/a_n \geq \frac{\theta b_n}{a_n}$ with $\theta = \frac{\zeta(2-\zeta)}{4+\zeta}\in(0,1)$, it holds
\be\label{result-tau0}
\tau_n\tau_{n-2}(4 L_{s}^2+72\beta^2 L_{K}^4\tau_{n-2}^2)\geq \zeta\theta~~ \mbox{or} ~~384 \tau_n \tau_{n-2}\beta L_{K}^2\geq \theta.
\ee
Define
\be\label{def:C1}
C_1:=\min\left\{\frac{\zeta\theta}{8L_{s}^2}, \frac{\zeta\theta}{144\beta^2 L_{K}^4}, \frac{\theta}{384\beta L_{K}^2}\right\},
\ee
we obtain from \eqref{result-tau0} that
\ben
\tau_n\tau_{n-2}\geq C_1~~ \mbox{or} ~~\tau_n\tau_{n-2}^3 \geq C_1.
\een
Hence, from Fact \ref{fact_mediant} (ii) we can obtain
\ben
\tau_{n-2} + \tau_n \geq \tau_{n-2} + \frac{C_1}{\tau_{n-2}}\geq C_1^{1/2}~~ \mbox{or}~~\tau_{n-2} + \tau_n \geq \tau_{n-2} +C_1/\tau_{n-2}^3 \geq  C_1^{1/4}.
\een
This completes the proof.
\end{proof}

Let $C_1>0$ be the constant in \eqref{def:C1}. Given any $\tau_{-1}=\tau_0>0$, set
\[
 d=\min\{C_1^{1/2},C_1^{1/4},2\tau_0\}.
\]
The second option still implies $\tau_{n-2}+\tau_n\ge d$, and $\tau_{-1}=\tau_0\ge d/2$ by construction. The following lemma establishes some important properties on $\{\tau_n\}$ and $\{\delta_n\}$, which are essential for establishing the convergence results of Algorithm \ref{algo2} with $\tau_n$ being computed directly by \eqref{cond-step-linear}. Since its proof is rather technical, we defer it to Appendix \ref{proof:lemma} for better readability of the main text.

\begin{lem}\label{lem_tau_bound}
The following claims hold.
\bi\item[(i)] For any integer $N > 0$, we have $\sum_{i=-1}^{N} \tau_i \geq C_2(N+2)$ for some $C_2>0$.
\item[(ii)] For any $\underline{\delta} \in (0, 1)$, there exists an infinite subsequence $\{ n_j : j \geq 1\} \subseteq \{1, 2, \cdots\}$ such that $\delta_{n_j} \geq \underline{\delta}$ and $\tau_{n_j} \geq C_2/2$.
\ei
\end{lem}

We now establish global convergence of the iterates and an $\cO(1/N)$ ergodic sublinear convergence rate for Algorithm \ref{algo2} with $\tau_n$ being estimated by \eqref{cond-step-linear}, for solving linear case.

\begin{thm}[Global convergence]\label{thm12-linear}
Let $\{(z_n, y_n)\}$ be generated by Algorithm \ref{algo2} with step size $\tau_n$ being computed by \eqref{cond-step-linear}. Then, $\{(z_{n}, y_n)\}$ converges to a solution of (\ref{saddle_point}) with $H(x)=Kx$.
\end{thm}
\begin{proof}
By (ii) of Lemma \ref{lem_tau_bound}, there exists an infinite sequence $\{ n_j : j \geq 1\}$ such that $\tau_{n_j} \geq C_2/2$ and $\delta_{n_j}\geq \underline{\delta}$. Hence, by the definition of $\mathcal{R}_n$ and Lemma \ref{lem_tau_bound}, we have
\ben
\zeta\sum_{j=1}^\infty \left(\beta \delta_{n_j}\|\tau_{n_j-1}e_{n_j}\|^2 + \phi_{n_j}\right)\leq\sum_{n=0}^\infty \mathcal{R}_{n+1} < \infty.
\een
This implies
\be\label{limit_xz-linear}
\lim\limits_{j\rightarrow\infty}\|\tau_{n_j-1}e_{n_j}\|=0,~~ \lim\limits_{j\rightarrow\infty}\|x_{n_j+1}-x_{n_j}\|=0~~\mbox{and}~~ \lim\limits_{j\rightarrow\infty}\|x_{n_j}-z_{n_j}\|=0,
\ee
from the definition of $\phi_n$ in \eqref{psi_bound}, so $\lim\limits_{j\rightarrow\infty}\|\widetilde{y}_{n_j}-y_{n_j-1}\| =\lim\limits_{j\rightarrow\infty}\|\tau_{n_j-1}e_{n_j}\|=0$. Recall the update rule
\[
\tilde y_{n_j}=y_{n_j-1}+\beta \tau_{n_j-1} e_{n_j}.
\]
Since $\{y_{n_j-1}\}$ is bounded as a subsequence of $\{y_n\}$,
and $\tau_{n_j-1} e_{n_j}\to 0$, we conclude that $\{\tilde y_{n_j}\}$ is bounded.

Moreover, noticing
\ben
\zeta\sum_{j=1}^\infty \left( \frac{\beta}{\rho}\|\tau_{n_j}e_{n_j}\|^2 + \phi_{n_j}\right)\leq\sum_{n=0}^\infty \mathcal{R}_{n+1} < \infty,
\een
we obtain $\lim\limits_{j\rightarrow\infty} \|e_{n_j}\|=0$ and $\lim\limits_{j\rightarrow\infty}\|y_{n_j}-y_{n_j-1}\|=0$.
Recall the boundedness of $\{(x_n,z_n,y_n)\}$ from Lemma \ref{lem-en-1}, there exist a subsequence of $\{n_j: j\geq 1\}$, still denoted as $\{n_j: j\geq 1\}$, and a point $(x^*,y^*)$ such that
$\lim\limits_{j\rightarrow\infty} z_{n_j} = x^*$ and $\lim\limits_{j\rightarrow\infty} y_{n_j-1}=y^*$.
Using \eqref{limit_xz-linear} gives $\lim_{j \to \infty} x_{n_j+1} = \lim_{j \to \infty} x_{n_j}=x^*$. it follows from $\lim\limits_{j\rightarrow\infty}\|\widetilde{y}_{n_j}-y_{n_j-1}\|=0$ that
$\lim_{j \to \infty}\widetilde{y}_{n_j}=y^*$. Set $w^*:=\lim\limits_{j\rightarrow\infty} w_{n_j}$, we have $w^*= \lim\limits_{j\rightarrow\infty} (Kx_{n_j}-e_{n_j})=Kx^*$ from $\lim\limits_{j\rightarrow\infty} \|e_{n_j}\|=0$.

Similar to \eqref{temp_01} and \eqref{temp_001}, for any $(x,w)$, there hold
\begin{equation} \label{sub-optmal-linear}
\left\{\ba{l}
\tau_{n_j} (g(x_{n_j+1})-g(x))
\leq  \langle x_{n_j+1}-z_{n_j} +\tau_{n_j} \nabla s(x_{n_j})+ \tau_{n_j} K^\top \widetilde{y}_{n_j}, ~ x-x_{n_j+1} \rangle, \\
f(w_{n_j})-f(w)\leq  - \big\langle \widetilde{y}_{n_j}, ~w-w_{n_j} \big\rangle.
\ea
\right.
\end{equation}
Then, dividing both sides of the first inequality in \eqref{sub-optmal-linear} by $\tau_{n_j} \geq C_2/2 > 0$, and using Assumption \ref{asmp-0} and the closedness (and hence lower semicontinuity) of $g$ and $f$, we let $j\rightarrow\infty$ and obtain
\begin{equation} \label{thm12-1-linear}
g(x^*)-g(x)\leq  \langle \nabla s(x^*)+K^\top y^*, ~ x-x^* \rangle \text{~~and~~} f(w^*)-f(w)\leq  - \big\langle y^*, ~w-w^* \big\rangle.
\end{equation}
Since \eqref{thm12-1-linear} holds for any $(x, w)\in \R^q\times \R^p$, we have $-\nabla s(x^*)-K^\top y^*\in \partial g(x^*)$ and $y^* \in \partial f(w^*)$. Recalling that $Kx^*=w^*$, we obtain $(x^*, w^*, y^*)\in \Omega$.

It remains to pass from the extracted subsequence to the whole sequence, and this step is immediate once stated. Since $J(x_n,w_n,y^*)\geq 0$, Lemma \ref{lem1} gives $\mathcal{E}_{n+1}(y^*)\leq\mathcal{E}_n(y^*)-\mathcal{R}_n$, so $\{\mathcal{E}_n(y^*)\}$ is nonnegative and nonincreasing. Along the extracted subsequence $\mathcal{E}_{n_j+1}(y^*)\rightarrow0$, because $\lim_{j}z_{n_j+1}=\lim_{j}\frac{1}{2}(x_{n_j+1}+z_{n_j})=x^*$, $\lim_{j}y_{n_j}=y^*$ (recall $\lim_{j}\|\tau_{n_j}e_{n_j}\|=0$ from \eqref{limit_xz-linear}), and the two remaining terms of $\mathcal{E}_{n_j+1}(y^*)$ are controlled by the estimate
\be\label{lin-rem}
\beta\tau_{n}(2\tau_{n-1}-\tau_n)\|e_{n}\|^2+\phi_{n}\leq 2\mathcal{R}_{n+1}/\zeta,
\ee
whose right-hand side is summable in $n$, hence tends to zero along any subsequence. Since a nonincreasing sequence whose subsequence tends to $0$ tends to $0$ itself, we conclude $\mathcal{E}_{n}(y^*)\rightarrow0$, which by \eqref{lem1} gives $\lim_{n}z_n=x^*$ and $\lim_{n}y_n=y^*$.
\end{proof}

Note that $\widetilde y_n$ enters the above argument only through the limit $\widetilde y_{n_j}\rightarrow y^*$ used to derive \eqref{thm12-1-linear}, whereas the descent estimate involves only $x_n$, $w_n$ and $y_n$; this is why the boundedness of a single subsequence $\{\widetilde y_{n_j}\}$, rather than of the full sequence, is sufficient in the $\tau_{\max}$-free setting.

Notice that the feasible set $\{(x,w)~|~Kx-w=0\}$ is convex, $J(x,w,y)$ is convex in $x$ and $w$ for any $y\in \R^p$, so Jensen's inequality applies for any $y\in \R^p$. Hence, an ergodic $O(1/N)$ convergence rate is established in the following theorem, measured by the function-value residual and constraint violation. For completeness, we include its proof in Appendix \ref{proof:thm22-linear}.

\begin{thm}[Sublinear convergence rate]\label{thm22-linear}
Define ${\hat x}_N$, ${\hat w}_N$ and $s_N$ as in Theorem \ref{thm22}.
There exists $N_0>1$ and $C>0$ such that, for any $N\geq N_0$ and the same constant $c_1$ as in Theorem \ref{thm22}, it holds
\ben
|\Psi({\hat x}_N,{\hat w}_N)-\Psi^{\star}| \leq {C \over N}
\text{~~and~~}
\|K{\hat x}_N-{\hat w}_N\| \leq   {2C \over c_1N}.
\een
\end{thm}

\section{Linear convergence under metric subregularity}
\label{sec:lin}

Theorem \ref{thm22} is a worst-case statement, its $O(1/N)$ bound holds uniformly over the class of problems and therefore does not distinguish the instances on which FulAda-PDA is much faster. In this section we show that, if the optimality system of \eqref{two-block} satisfies a local error bound at its solutions, the energy $\mathcal{E}_n(y^\star)$ of Lemma \ref{lem1} decays geometrically.  Algorithm \ref{algo2} and Subroutine \ref{subr2} are used without any modification.

For $u=(x,w,y)\in\R^q\times\R^p\times\R^p$, we define the KKT residual
\begin{equation}\label{lin:rho}
r(u):=\dist\big(0,\partial g(x)+\nabla s(x)+H'(x)^\top y\big)
+\dist\big(0,\partial f(w)-y\big)+\|H(x)-w\|,
\end{equation}
with $\dist(0,\emptyset):=+\infty$. By \eqref{def:Omegas}, $r(u)=0$ if and only if $u\in\Omega$. Set $u_n:=(x_n,w_n,\widetilde{y}_n)$, the inclusions \eqref{def:pn} and \eqref{tilde-y-f} give $p_n\in\partial g(x_n)+\nabla s(x_n)+H'(x_n)^\top\widetilde{y}_n$ and $\widetilde{y}_n\in\partial f(w_n)$. Recall that $H(x_n)-w_n=e_n$, we have
\begin{equation}\label{lin:rho-iter}
r(u_n)\le\|p_n\|+\|e_n\|,
\end{equation}
which is computable from the quantities monitored in Section \ref{sec-test}.

\begin{asmp}[Local error bound]\label{asmp:ms}
For every $\bar u\in\Omega$ there exist $\kappa\ge1$ and a neighbourhood $U$ of $\bar u$ such that
\begin{equation}\label{lin:ms}
\dist(u,\Omega)\le\kappa\,r(u)\qquad\text{for all }u\in U .
\end{equation}
\end{asmp}

Set
\begin{equation}\label{lin:Phi}
\begin{aligned}
\Phi_n&:=\phi_{n-1}+\beta\tau_{n-1}(2\tau_{n-2}-\tau_{n-1})\|e_{n-1}\|^2,\\
V_n&:=\Phi_n+\inf_{(x^\star,w^\star,y^\star)\in\Omega}\Big\{2\|z_n-x^\star\|^2 +\frac1\beta\|y_{n-1}-y^\star\|^2\Big\}.
\end{aligned}
\end{equation}
For a singleton solution set $\Omega$, $V_n$ is the energy $\mathcal{E}_n(y^\star)$ of Lemma \ref{lem1}. For every saddle point $(x^\star, w^\star, y^\star)\in\Omega$ we have $J(x_n,w_n,y^\star)\ge0$, so Lemma \ref{lem1} gives $\mathcal{E}_{n+1}(y^\star)\le\mathcal{E}_n(y^\star)-\mathcal{R}_n$. Taking the infimum over the same set of reference points on both sides gives
\begin{equation}\label{lin:A}
0\le\Phi_n\le V_n,\qquad
\Phi_n\le\frac2\zeta\,\mathcal{R}_n,\qquad
V_{n+1}\le V_n-\mathcal{R}_n,
\end{equation}
where the second inequality follows directly from the definitions of $\Phi_n$ and $\mathcal{R}_n$.

\begin{lem}\label{lem:lin}
There exists an instance-dependent constant $C_0>0$ such that for every $n\ge2$,
\begin{equation}\label{lin:res}
\|p_n\|^2+\|e_n\|^2+\|z_n-x_n\|^2+\|y_{n-1}-\widetilde{y}_n\|^2\le C_0\,\Phi_n .
\end{equation}
\end{lem}

\begin{proof}
Let $v:=\underline{\tau}/\tau_{\max}$, we have $\delta_{n-1}\ge v$ and $\tau_{n-1}\le\rho\,\tau_{n-2}$ from Remark \ref{rem-tau}(2), while $\eta_{n-1}\ge2\zeta$. Since $\phi_{n-1}=\frac{\delta_{n-1}\eta_{n-1}}2\max\{\|x_{n-1}-z_{n-1}\|^2,\|\triangle x_n\|^2\}$, and $\tau_{n-1}(2\tau_{n-2}-\tau_{n-1})\ge(2-\rho)\tau_{n-2}\tau_{n-1}\ge(2-\rho)\underline{\tau}^2$, we have
\begin{equation}\label{lin:Phi-lb}
\Phi_n\ge v\zeta\max\{\|x_{n-1}-z_{n-1}\|^2,\|\triangle x_n\|^2\}+\beta(2-\rho)\underline{\tau}^2\|e_{n-1}\|^2 .
\end{equation}
In particular, we observe $\|z_{n-1}-x_n\|^2\le2(\|z_{n-1}-x_{n-1}\|^2+\|\triangle x_n\|^2)\le4\Phi_n/(v\zeta)$. By \eqref{xy_updating}, $z_n-x_n=(z_{n-1}-x_n)/2$, so $\|z_n-x_n\|^2\le\Phi_n/(v\zeta)$.

It follows Lemma \ref{lem-en-1}(ii) and $\tau_{n-2}\le\tau_{n-1}/v$ that
\[
\|e_n\|^2\le\frac{1}{v^2}\big(15\|e_{n-1}\|^2+9L_{yx}^2\|\triangle x_n\|^2\big),
\]
which together with \eqref{lin:Phi-lb} gives $\|e_n\|^2\le C_e\Phi_n$ with $C_e:=v^{-2}\big(15/(\beta(2-\rho)\underline{\tau}^2)+9L_{yx}^2/(v\zeta)\big)$. Using $\widetilde{y}_n-y_{n-1}=\beta\tau_{n-1}e_n$ gives $\|y_{n-1}-\widetilde{y}_n\|^2\le\beta^2\tau_{\max}^2C_e\Phi_n$.

Next, \eqref{cond-step} and $a_n\ge0$ give $\tau_na_n\le(2-\zeta)b_n$, and by the definition of $b_n$ in Subroutine \ref{subr2},
\[
\tau_{n-1}b_n=(1-\zeta)\phi_{n-1}+\beta\tau_{n-1}\big((2-\zeta)\tau_{n-2}- \tau_{n-1}\big)\|e_{n-1}\|^2\le\Phi_n.
\]
Consequently, we obtain
\[
\|p_n\|^2\le\frac{2\|z_{n-1}-x_n\|^2}{\tau_{n-1}^2}+2a_n
\le\frac{8\Phi_n}{v\zeta\underline{\tau}^2}+\frac{2(2-\zeta)\Phi_n}{\underline{\tau}^2}.
\]
 Inequality \eqref{lin:res} follows with
\[
C_0:=\frac1{v\zeta}+\frac{8}{v\zeta\underline{\tau}^2}+ \frac{2(2-\zeta)}{\underline{\tau}^2}+C_e\big(1+\beta^2\tau_{\max}^2\big),
\]
which depends only on $\beta$, $\zeta$, $\underline{\tau}$, $\tau_{\max}$ and the Lipschitz constants of $H$ on bounded sets.
\end{proof}

\begin{thm}[Linear convergence]\label{thm:lin}
Under Assumption \ref{asmp:ms}, there exist $n_0\ge2$ and $\theta\in(0,1)$ such that
\begin{equation}\label{lin:contract}
V_{n+1}\le\theta V_n\qquad\text{for all } n\ge n_0 .
\end{equation}
Consequently $\|p_n\|+\|e_n\|$, $\Phi_n$ and $\dist(u_n,\Omega)$ are $O(\theta^{(n-n_0)/2})$, and $u_n$ converges R-linearly to a single point of $\Omega$.
\end{thm}

\begin{proof}
By Theorem \ref{thm12}, $(z_n, y_n)\to(x^*, y^*)$ at a primal-dual solution. Since $x_n=2z_n-z_{n-1}\to x^*$, $\tau_n\ge\underline{\tau}$ and $e_n\to0$ by \eqref{limit_xz}, we have $u_n\to u^*:=(x^*,H(x^*),y^*)\in\Omega$.

Apply the local error bound \eqref{lin:ms} at $\bar u$. For all $n\ge n_0$ (with $n_0$ large enough) we have $u_n\in U$, hence $\dist(u_n,\Omega)\le\kappa r(u_n)$. Using \eqref{lin:rho-iter} and \eqref{lin:res} gives
\begin{equation}\label{lin:dist}
\dist^2(u_n,\Omega)\le2\kappa^2\big(\|p_n\|^2+\|e_n\|^2\big)\le2\kappa^2C_0\Phi_n .
\end{equation}
For any solution $(x^\star,w^\star,y^\star)\in\Omega$. Inserting $x_n$ between $z_n$ and $x^\star$, and $\widetilde{y}_n$ between $y_{n-1}$ and $y^\star$, and applying $\|a+b\|^2\le2\|a\|^2+2\|b\|^2$ gives
\[
2\|z_n-x^\star\|^2+\frac1\beta\|y_{n-1}-y^\star\|^2
\le M\Big(\|z_n-x_n\|^2+\|y_{n-1}-\widetilde{y}_n\|^2+\|x_n-x^\star\|^2+\|\widetilde{y}_n-y^\star\|^2\Big),
\]
with $M=\max\{4,2/\beta\}$. Since $\|x_n-x^\star\|^2+\|\widetilde{y}_n-y^\star\|^2\le\|u_n-(x^\star,w^\star,y^\star)\|^2$, taking the infimum over $(x^\star,w^\star,y^\star)\in\Omega$ in the definition \eqref{lin:Phi} of $V_n$ yields, by \eqref{lin:dist} and \eqref{lin:res},
\[
V_n\le\Phi_n+M\big(C_0+2\kappa^2C_0\big)\Phi_n=B\Phi_n, ~~\forall n\geq n_0,
\]
with $B=1+M\big(C_0+2\kappa^2C_0\big)$. It follows \eqref{lin:A} that
\ben
V_{n+1}\le V_n-\mathcal{R}_n\le V_n-\frac{\zeta}{2}\Phi_n\le\big(1-\frac{\zeta}{2B}\big)V_n,, ~~\forall n\geq n_0,
\een
which is \eqref{lin:contract} with $\theta:=1-\zeta/(2B)\in(0,1)$.

For $n\ge n_0$, this gives $V_n\le\theta^{n-n_0}V_{n_0}$. Consequently, by \eqref{lin:res} and \eqref{lin:dist}, the quantities $\Phi_n$, $\|p_n\|^2+\|e_n\|^2$ and $\dist^2(u_n,\Omega)$ are each bounded by a constant multiple of $V_n$, which is the asserted $O(\theta^{(n-n_0)/2})$ estimate. For the convergence to $u^*$, note that $\|z_n-z_{n-1}\|=\|z_n-x_n\|$ and $\|y_n-y_{n-1}\|=\beta\tau_n\|e_n\|\le\beta\tau_{\max}\|e_n\|$, whose squares are $O(\Phi_n)$; summing the geometric tails gives $\|(z_n,y_n)-(x^*,y^*)\|=O(\theta^{(n-n_0)/2})$. The same bound holds for $x_n$ and $\widetilde{y}_n$ by \eqref{lin:res}, and for $w_n=H(x_n)-e_n$ by the local Lipschitz continuity of $H$.
\end{proof}

\begin{cor}\label{cor:lin-complexity}
Set $D:=(2C_0V_{n_0})^{1/2}$. Then $\|p_n\|+\|e_n\|\le D\theta^{(n-n_0)/2}$ for all $n\ge n_0$; hence, for every tolerance $\epsilon>0$, the residual $r(u_n)$ is below $\epsilon$ for every integer
\[
n\;\ge\; n_0+\max\Big\{0,\Big\lceil\frac{2\log(D/\epsilon)}{\log(1/\theta)}\Big\rceil\Big\},
\]
that is, FulAda-PDA reaches an $\epsilon$-accurate solution within $O(\log(1/\epsilon))$ iterations after entering the neighbourhood $U$ of Assumption \ref{asmp:ms}.
\end{cor}

\begin{proof}
By \eqref{lin:A} and \eqref{lin:res}, $\|p_n\|^2+\|e_n\|^2\le C_0\Phi_n\le C_0V_n\le C_0\theta^{n-n_0}V_{n_0}$, and $\|p_n\|+\|e_n\|\le\sqrt2\,\sqrt{C_0\Phi_n}$. The claim follows by imposing $D\theta^{(n-n_0)/2}\le\epsilon$.
\end{proof}

\begin{rem}[Sufficient conditions for \eqref{lin:ms}]\label{rem:suff}
Besides strong monotonicity of the primal--dual map, and Robinson's constraint qualification together with the second-order sufficient condition and strict complementarity for smooth nonlinear programs \cite{KlatteKummer2002}, the condition holds in the polyhedral case: if $H$ is affine, $s$ is quadratic and $g,f$ are piecewise linear--quadratic, then $\Omega$ is a polyhedron and the KKT map of \eqref{two-block} is piecewise polyhedral, so that a local error bound holds at every solution \cite{Robinson1981,LuoTseng1993}. The dual LASSO problem of Section \ref{sec-test} is of this type ($g=0$, $s$ quadratic, $H(x)=A^\top x$, $f=\iota_{[-\lambda,\lambda]^p}$), so Theorem \ref{thm:lin} predicts a linear rate for every fixed instance (see Figure \ref{Fig-rate-lasso} in Section \ref{sec: results_linear}), without requiring a conditioning assumption on \(A\).

The constants are instance-dependent: $\theta$ depends on the data through $\kappa$, $C_0$ and hence through $\underline{\tau}$ and $\tau_{\max}$. Since $\underline{\tau}$ may be as small as $C_1/\tau_{\max}^3$ by Lemma \ref{lem_bound1}, the guaranteed factor is pessimistic; in all our experiments $\tau_n$ stays in a moderate range far from this worst case.
\end{rem}

\begin{rem}[The linear case without $\tau_{\max}$]\label{rem:nomax}
The argument uses $\tau_n\le\tau_{\max}$ only through Lemma \ref{lem_bound1}. Hence rule \eqref{result-tau} is covered by Theorem \ref{thm:lin} whenever its step sizes are bounded above: choosing $\tau_{\max}$ larger than that bound and than $\tau_0$ leaves the trajectory unchanged, since the safeguard never becomes active. Without such a bound, only the sublinear estimate of Theorem \ref{thm22-linear} is available, and a linear rate remains open.
\end{rem}

\begin{rem}[Sharpness]\label{rem:sharp}
Condition \eqref{lin:ms} cannot be dropped, not even under strong convexity of $f^*$ and a linear coupling $\Phi(x,y)$. Take $q=p=1$, $H=s=0$, $g(x)=x^4/4$ and $f(w)=w^2/2$. Then, we have $\Omega=\{(0,0,0)\}$ and $r(x,0,0)=|x|^3$, so the local error bound \eqref{lin:ms} fails at $u^*=0$. Choose $x_0=z_0>0$, $y_0=\widetilde{y}_0=0$ and $\tau_{-1}=\tau_0=\tau_{\max}$, all dual quantities vanish and the primal updates read
\[
z_{n-1}=x_n+\tau_{n-1}x_n^3=x_n+\tau_{\max}x_n^3,\qquad z_n=x_n+\tfrac12\tau_{\max}x_n^3 ,
\]
because $a_n=0$ and $b_n>0$ keep $\tau_n=\tau_{\max}$ in \eqref{cond-step}. Since $z_n-z_{n-1}=-\tfrac12\tau_{\max}x_n^3<0$, it holds $z_n\downarrow 0$, $x_n/z_{n-1}\to1$ and
\[
z_n^{-2}-z_{n-1}^{-2}=\frac{\tau_{\max}x_n^3(z_n+z_{n-1})}{2z_n^2z_{n-1}^2}\longrightarrow\tau_{\max},
\]
so that $z_n\sim x_n\sim(\tau_{\max}n)^{-1/2}$. This implies that the iterates converge sublinearly, in agreement with the failure of \eqref{lin:ms}.
\end{rem}

\section{Numerical experiments}
\label{sec:num}
\label{sec-test}
In this section, we evaluate the proposed algorithms on both synthetic data and benchmark datasets from LIBSVM \cite{Chang2011Libsvm}. We consider problems with linear and nonlinear coupling terms and compare FulAda-PDA (Algorithm \ref{algo2}) with the following methods:
\bi
\item ALiA  (adaptive linearized ADMM) \cite{jang2026ALiA};
\item adaPDM$^+$ (adaptive proximal algorithms using linesearch) \cite{Latafat2025Adaptive};
\item aGRAAL  (fully adaptive golden ratio algorithm) \cite{Malitsky2019Golden};
\item APDB-yx (PDA with backtracking) \cite{hamedani2021primal} and its restarted version \cite{aybat2026restarted}, denoted by rAPDB-yx;
\item PDAc-L (a convex-combination primal--dual algorithm with line search \cite{CHYZ2026}).
\ei

For all tests involving the nonlinear operator \(H(x)\), we take \(\tau_{\max}=10^{6}\) and \(\zeta=10^{-6}\) in our adaptive step-size estimation (Subroutine \ref{subr2}). For the linear case \(H(x)=Kx\), the upper bound constraint $\tau_n\leq \tau_{\max}$ on the step size is removed.

\subsection{Termination criteria}
From the primal and dual proximal updates in  Algorithm \ref{algo2} and $\widetilde{y}_{n}=\prox_{\beta\tau_{n-1} f^*}(y_{n-1}+\beta\tau_{n-1} H(x_{n}))$, we obtain the following inclusions:
\be
p_{n} &:=& \frac{1}{\tau_{n-1}}\big(z_{n-1} - x_n\big) +  \big(h_n - h_{n-1}\big) \in \partial g(x_n) + h_n, \label{def:pn}\\
d_n &:=& \frac{1}{\beta\tau_{n-1}}\big(y_{n-1} - \widetilde{y}_n\big)=-e_n
\in \partial f^*(\widetilde{y}_n) - H(x_n).\label{def:dn}
\ee
The sequence $\{(p_n, d_n)\}$ can be computed efficiently without additional gradient evaluations or matrix-vector products. Since $h_n=\nabla s(x_{n})+H'(x_n)^\top \widetilde{y}_n$ and $(p_n, d_n) \in T (x_n, \widetilde{y}_n)$, where $T(x, \widetilde{y}) := (\partial g(x) + \nabla s(x)+H'(x)^\top \widetilde{y}, \partial f^*(\widetilde{y}) - H(x))$ denotes the operator associated with the primal--dual optimality conditions \eqref{def:Omegas}, the quantity $\|(p_n, d_n)\| \ge \operatorname{dist}(0, T (x_n, \widetilde{y}_n))$ serves as a measure of optimality and can be used as a termination criterion. For the linear cases, we terminate all the tested methods when
\ben
\mbox{Residual}:=\max\{\|p_n\|_1, \|d_n\|_1\}\leq \epsilon
\een
for a given tolerance $\epsilon>0$. Once FulAda-PDA terminates at iteration $n$, the pair \((x_n, w_n, \widetilde{y}_n)\) is returned as the output. Here, we adopt $\widetilde{y}_n$ instead of $y_n$ because $\widetilde{y}_n\in \dom f^*$, while $y_n$ may fall outside $\dom f^*$. Noticing the definition of the KKT residual $r(u_n)$ in \eqref{lin:rho} and $\|d_n\|=\|e_n\|$, we obtain
\be\label{r_res}
r(u_n)\leq \|p_n\|+\|d_n\|\leq 2\mbox{Residual}.
\ee

All experiments were run on a 64-bit Windows machine with an Intel Core i5-4590 CPU at 3.30 GHz and 8 GB of RAM. The code is available at \url{https://github.com/xkchang-opt/FulAda-PDA}. The results demonstrate the efficiency of FulAda-PDA relative to the compared adaptive methods on the tested instances.

\subsection{Numerical results for the linear $H(x)$}
\label{sec: results_linear}
In this subsection, we consider the linear case $H(x)=Kx$ and test problem
\ben
\min_{x\in\mathbb{R}^q} g(x)+s(x)+f(Kx).
\een
Following the experimental setups in \cite{Latafat2025Adaptive,jang2026ALiA}, we use several benchmark datasets from LIBSVM \cite{Chang2011Libsvm}. Specifically, we test the dual LASSO problem
\[
\begin{array}{ll}
\min_{x\in\mathbb{R}^q} ~~ \dfrac14\|x\|_2^2 - b^\top x,~~
\operatorname*{s.t.,} ~~\|A^\top x\|_\infty \le \lambda,
\end{array}
\]
where $A\in\mathbb{R}^{q\times p}$, $b\in\mathbb{R}^q$, and $\lambda>0$. This problem can be cast as \eqref{two-block} with $g(x)=0$, $s(x)=(1/4) \|x\|^2 - b^\top x$, $H(x)=A^\top x$ and $f(w)=\iota_{[-\lambda,\lambda]^p}(w)$.

\begin{figure}[htpb]
\center
\subfigure[abalone, $q = 4177$, $p = 8$]
{\includegraphics[width=0.32\textwidth]{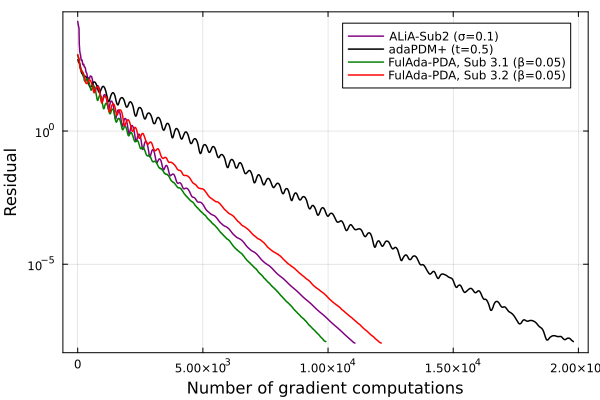}}
\subfigure[cpusmall scale, $q = 8192, p = 12$]
{\includegraphics[width=0.32\textwidth]{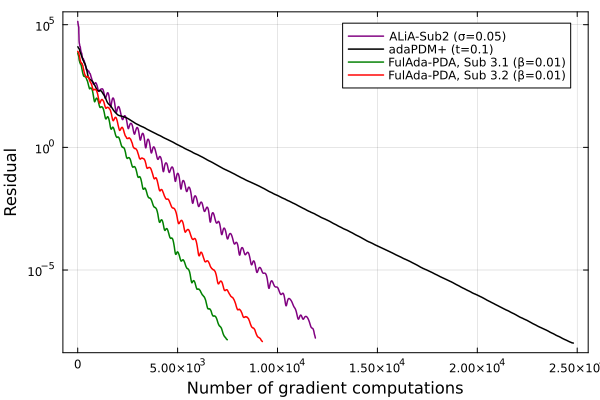}}
\subfigure[phishing, $q = 11055, p = 68$.]
{\includegraphics[width=0.33\textwidth]{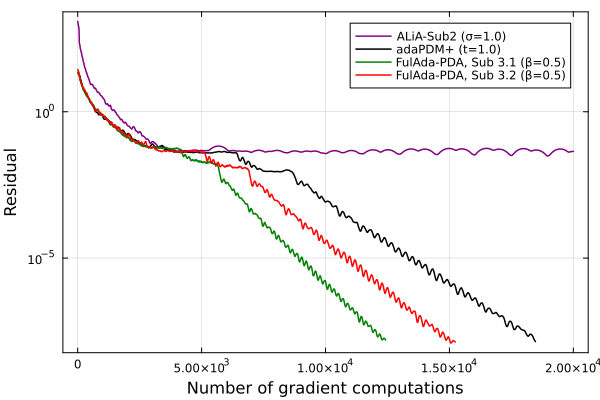}}
\caption{Performance of FulAda-PDA versus PDAc-L, adaPDM$^+$ and ALiA on the dual LASSO problem with $\lambda = 0.1$.
}\label{Fig-Dual-lasso}
\end{figure}

We use the \texttt{abalone}, \texttt{cpusmall scale}, and \texttt{phishing} datasets and plot the residual measure Residual$:=\max\{\|p_n\|_1, \|d_n\|_1\}$ against the number of calls to gradient operations, which in all problems correspond to the most costly operation. This counts all gradient evaluations, together with every additional trial evaluation incurred by line-search based methods.
Parameters $t>0$ in adaPDM$^+$ and $\sigma>0$ in ALiA are adopted as in \cite{jang2026ALiA}, since they were tuned for the best performance by a grid search. Thus, we tuned FulAda-PDA as in \cite{Latafat2025Adaptive,jang2026ALiA} by a grid search over $\beta\in [0.01, 100]$ to achieve the best performance. Figure \ref{Fig-Dual-lasso} shows the results from FulAda-PDA, PDAc-L, adaPDM$^+$ and ALiA on the dual LASSO problem. We can see that FulAda-PDA generally outperforms or is competitive with the other adaptive baselines in terms of gradient evaluations.

\begin{figure}[htpb]
\center
\subfigure[cpusmall scale, $q = 8192, p = 12$]
{\includegraphics[width=0.42\textwidth]{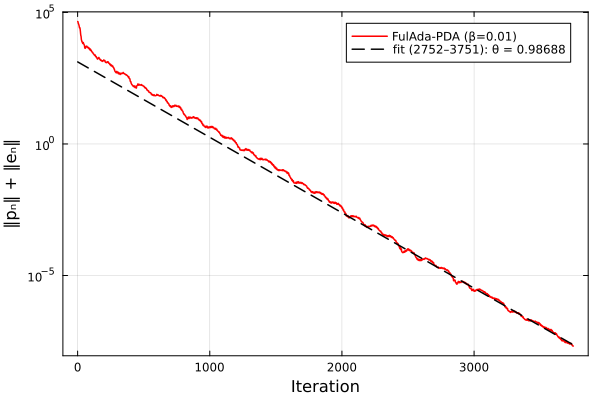}}
\subfigure[phishing, $q = 11055, p = 68$.]
{\includegraphics[width=0.43\textwidth]{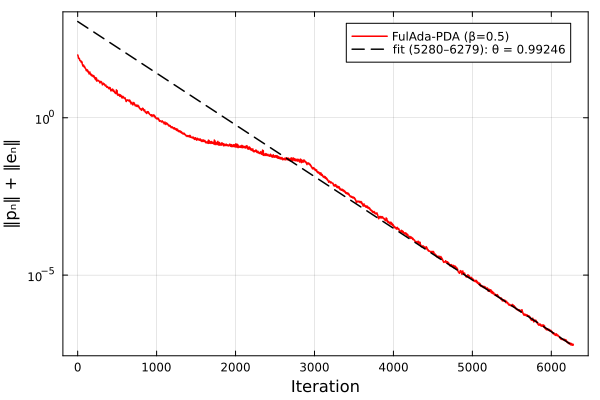}}
\caption{R-linear convergence of FulAda-PDA on the dual LASSO problem with $\lambda = 0.1$.
}\label{Fig-rate-lasso}
\end{figure}

Moreover, for FulAda-PDA, we plot the residual $\|p_n\|+\|e_n\|$ with
iteration in Figure \ref{Fig-rate-lasso}, which decreases almost linearly on the semilogarithmic scale, confirming the predicted geometric decay established in Theorem \ref{thm:lin} and Remark \ref{rem:suff}. The tail fit using the last 1000 iterations yields \(\theta=0.98688\) for the \texttt{cpusmall scale} and \(\theta=0.99246\) for the \texttt{phishing}. These results provide strong numerical evidence of stable R-linear convergence after the initial transient.

\begin{figure}[htpb]
\center
\subfigure[cpusmall scale, $q = 8192, p = 12$]
{\includegraphics[width=0.4\textwidth]{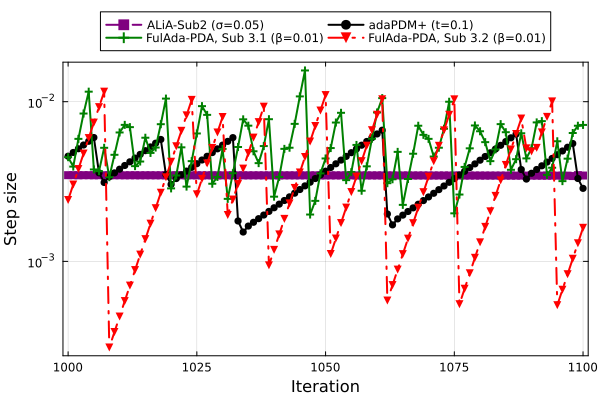}}
\subfigure[centered moving averages of the same iterates, radius $10$]
{\includegraphics[width=0.4\textwidth]{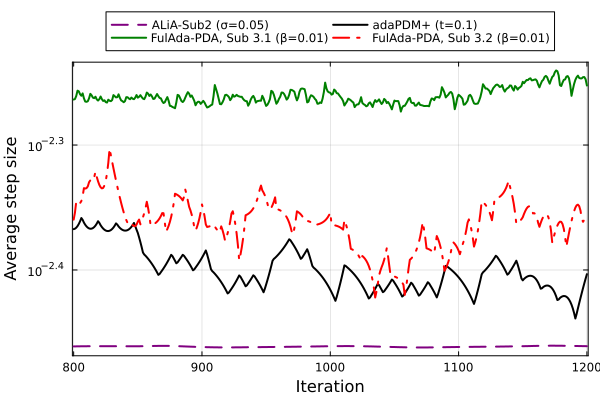}}
\caption{Illustrative comparison of the primal--dual balanced step-size scales of FulAda-PDA, PDAc-L, adaPDM\(^+\), and ALiA, together with their centered moving averages. The moving averages use a radius of 10 points (21 points in total), with truncated windows at the endpoints.
}\label{Fig-lasso-step}
\end{figure}

In Figure~\ref{Fig-lasso-step}, we compare the primal--dual balanced step-size scales of the four methods on the \texttt{cpusmall scale} data set. Recall that \(\tau_n\) denotes the primal step size of FulAda-PDA and PDAc-L, and \(\beta\) denotes its primal--dual ratio. Let \(\gamma_n^{\rm ada+}\) and \(t\) denote the corresponding primal step size and ratio for adaPDM\(^+\), and \(\gamma_n^{\rm ALiA}\) and \(\sigma\) denote those for ALiA. We plot $\sqrt{\beta}\tau_n$, $t\gamma_n^{\rm ada+}$ and $\sqrt{\sigma}\gamma_n^{\rm ALiA}$, which are the geometric means of the primal and dual step sizes. Figure~\ref{Fig-lasso-step} (a) shows these scales, while Figure~\ref{Fig-lasso-step} (b) shows their centered moving averages.

The step size of Subroutine~\ref{subr2} applied to the linear case can be written as $\tau_n=\frac{2-\zeta}{a_n/b_n+4/(3\tau_{n-1})}$.
Hence, \(\tau_n\) depends continuously on the local ratio \(a_n/b_n\) and the previous step size \(\tau_{n-1}\). The term \(4/(3\tau_{n-1})\) introduces a damping and memory effect, so the step size can adjust smoothly without switching abruptly between two regimes. In contrast, PDAc-L uses $\tau_n\leq\varphi\tau_{n-1}$ with $\varphi=6/5$. When the growth cap is active, the step is forced to \(\tau_n=\varphi\tau_{n-1}\). Repeated activation of this cap produces the growth-and-cutoff pattern visible in Figure~\ref{Fig-lasso-step} (a), while the local geometry may call for a different step size. The sequence from adaPDM\(^+\) exhibits a similar growth-and-cutoff pattern, although its update rule is different. ALiA exhibits a consistently smaller average scale, varies within a narrower range, and its step size remains unchanged in some iterations.

Moreover, since the step sizes condition in linesearch of PDAc-L  \cite[Algorithm 3.1]{CHYZ2026} is similar with that used in FulAda-PDA, the step-size curves of the two algorithms show a similar pattern. The moving averages in Figure~\ref{Fig-lasso-step} (b) is consistent with its faster adaptation for Subroutine~\ref{subr2} than for others, because the smooth rule can respond to local changes without waiting for the multiplicative cap to release.

\subsection{Numerical results for the nonlinear $H(x)$}
In this subsection, we tested our adaptive methods on two classes of nonlinear saddle-point problems: convex QCQPs and kernel matrix learning problems.

\subsubsection{Convex QCQP problems}
We tested a set of convex QCQPs with randomly generated data, following \cite{hamedani2021primal}. In particular, the problem is given by
\be\label{QCQP}
\left\{\ba{rcl}
s_{\text{opt}}&:=&\min\limits_{x\in X} s(x):=\frac{1}{2}x^\top A_0 x + b^\top_0 x \\
&& \mbox{s.t.~~} h_j (x):=\frac{1}{2}x^\top A_j x + b^\top_j x - c_j \leq 0,~~~
j \in \{ 1,\ldots,p\},
\ea\right.
\ee
where $X := [-10,10]^q$, and the problem data are generated randomly as follows: $\{b_j\}^p_{j=0} \subseteq \R^q$ with elements drawn from the standard Gaussian distribution, $\{c_j\}^p_{j=1} \subseteq \R$ with elements drawn from a uniform distribution over $[0, 1]$, and $A_j = \Lambda^\top_j S_j \Lambda_j$ for $j\in \{0,1,\ldots,p\}$. Here, $\Lambda_j \in \R^{q \times q}$ is a random orthonormal matrix, and $S_j \in \R^{q\times q}_+$ is a diagonal matrix whose diagonal elements are generated uniformly and randomly from the interval $[0, 100]$, with $0$ allowed as the diagonal element of $S_j$.

Define $H(x) := (h_1(x),\ldots,h_p(x))^\top$ and  $\Phi(x,y) :=  s(x) + \langle y, H(x)\rangle$ for $(x,y)\in\R^q\times\R^p$.
Then, \eqref{QCQP} can be represented as
$\min\nolimits_{x}\max\nolimits_{y} g(x)+\Phi(x,y)-f^*(y)$,
where $g(x)=\iota_{X}(x)$, the indicator function of $X$, and $f^*(y)=\iota_+(y)$, the indicator function of the nonnegative orthant. We terminated all tested methods when $\max\{e_{\text{obj}}(x_n), e_{\text{con}}(x_n)\} \leq \epsilon$, where
\be\label{stop-1}
e_{\text{obj}}(x) := |s(x)-s_{\text{opt}}|/\max\{1, |s_{\text{opt}}|\}
\text{~~and~~}
e_{\text{con}}(x) := \frac{1}{p}\sum^p\nolimits_{j=1} \max\{h_j (x),0\},
\ee
with   $s_{\text{opt}}$ being computed using MOSEK via CVX\footnote{Downloaded from http://cvxr.com/cvx/}.

\begin{figure}[htpb]
\center
\subfigure[]
{\includegraphics[width=0.45\textwidth]{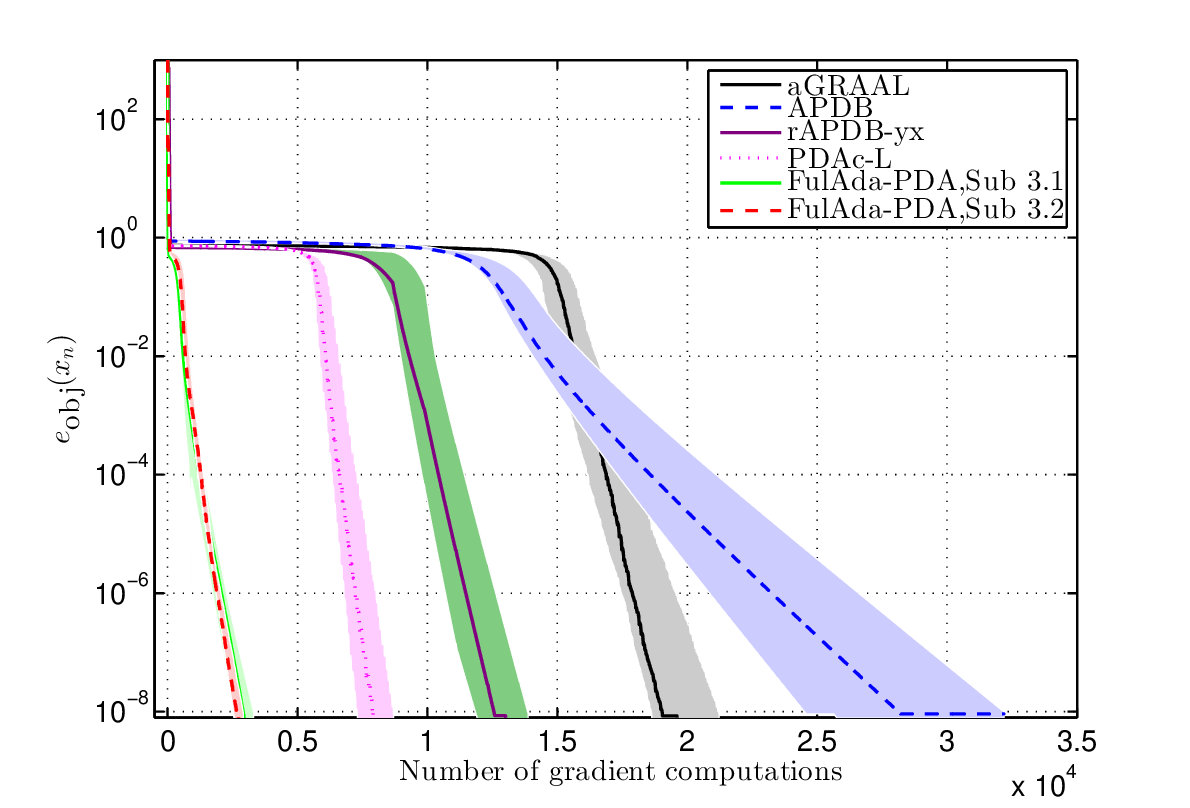}}
\subfigure[]
{\includegraphics[width=0.45\textwidth]{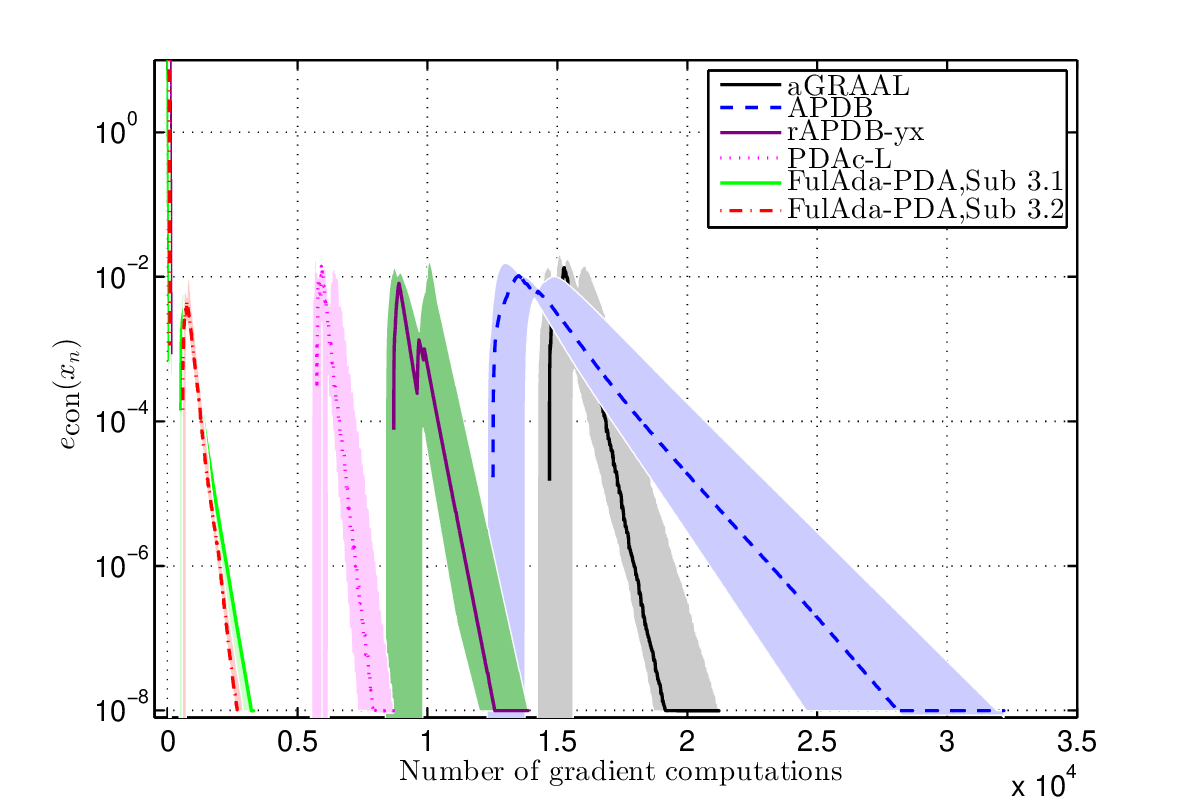}}
\caption{Comparison results in terms of the function-value residual (left) and constraint violations (right) on five random QCQPs with $q = 500$ and $p = 20$.
}\label{Fig-qcqp-5}
\end{figure}

We evaluated FulAda-PDA on five randomly generated QCQPs with $q = 500$ and $p = 20$, and set $\beta= 0.6$ for all the tested methods. We tested APDB-yx \cite{hamedani2021primal} and rAPDB-yx \cite{aybat2026restarted} with non-monotone step-size search strategies (restart frequency is set to 400 as in \cite{aybat2026restarted}), because rAPDB-yx achieved smaller iteration counts and CPU times in \cite[Table 3]{aybat2026restarted}. Figure \ref{Fig-qcqp-5} shows the results of $e_{\text{obj}}(x_n)$ and $e_{\text{con}}(x_n)$. Each solid line represents the median performance over the five random instances, and the shaded region around each line indicates the variation across the instances. As illustrated in Figure \ref{Fig-qcqp-5}, FulAda-PDA requires fewer gradient evaluations than the competing methods.

\begin{figure}[htpb]
\center
\includegraphics[width=0.5\textwidth]{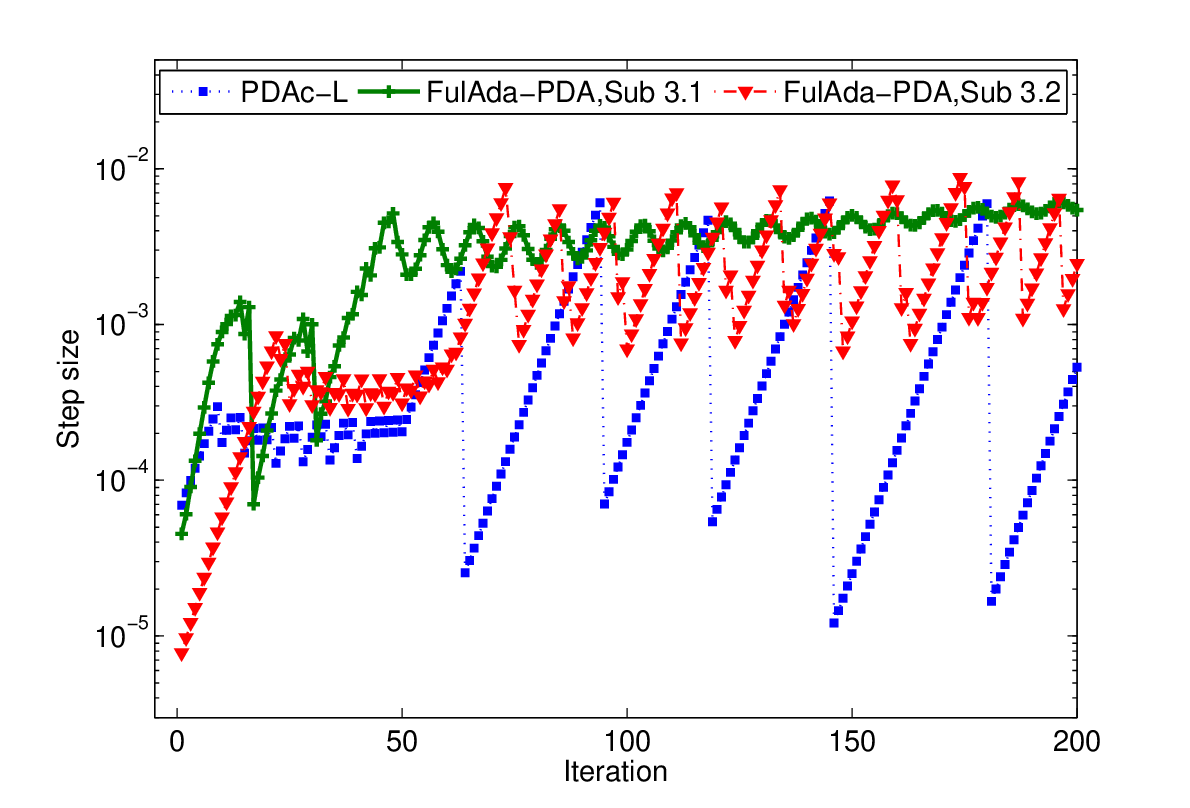}
\caption{Demonstrative plot of step sizes extracted from the simulations for a random QCQP with $q = 500$ and $p = 20$.
}\label{Fig-qcqp-step}
\end{figure}

The same mechanism is visible in Figure~\ref{Fig-qcqp-step}. The Subroutine~\ref{subr2} path adjusts continuously to the local variation of the gradient mappings. In contrast, PDAc-L repeatedly enters intervals in which \(\tau_n=\varphi\tau_{n-1}\), so the step size grows geometrically until the cap is released. In the tested QCQP instances, these cap-active intervals occur repeatedly, occasionally up to 10-30 times. This observation does not by itself establish that the cap is always harmful, but it explains why the safeguard can improve stability while slowing convergence on problems where the local geometry permits larger steps. As a quantitative counterpart to Figure~\ref{Fig-qcqp-step}, we recorded the step sizes over $1500$ iterations. They remained in the interval $[1.81\times10^{-5},\,6.03\times10^{-3}]$, a band of about $3\times10^{2}$, i.e., roughly two and a half orders of magnitude. Both the cap $\tau_{\max}=10^{6}$ and the theoretical floor $C_1\tau_{\max}^{-3}\approx10^{-18}C_1$ of Lemma~\ref{lem_bound1} are therefore many orders of magnitude away from the values the rule actually produces.

\begin{table}[htpb]
\caption{Comparison results of rAPDB-yx, PDAc-L and FulAda-PDA on the QCQP problems with different values of $(q, p)$.}
\label{table1}
\center
\footnotesize
\begin{tabular}{|c|c|c|rccc|rccc|rc|}
\hline
 &  & &\multicolumn{4}{|c|}{rAPDB-yx}&  \multicolumn{4}{|c|}{ PDAc-L}& \multicolumn{2}{|c|}{FulAda-PDA}\\
 &  & $\beta$& \multicolumn{4}{|c|}{\#GC=3$\times$\texttt{Iter}+2$\times$\#LS+\#R}& \multicolumn{4}{|c|}{\#GC=2$\times$\texttt{Iter}+\#LS}& \multicolumn{2}{|c|}{\#GC=2$\times$\texttt{Iter}}\\
$q$ & $p$ & &\texttt{Iter}& \texttt{Time} &\#LS	&\#GC& \texttt{Iter}& \texttt{Time} &\#LS &\#GC &\texttt{Iter}& \texttt{Time} \\
\hline
 &5  & 12 & 883  & 0.2  & 47 & 2745  &555 & 0.2  & 275 & 1385 & 406  & 0.1  \\
100&10   & 8 & 1344  & 0.6  & 62 & 4159  & 748  & 0.3  & 373 & 1869 &212  & 0.1 \\ 	
   & 30  & 3 & 1931 & 2.5  & 73 &5943  & 1355 & 1.3  & 682& 3392 & 1359 & 1.0\\
 \hline
 &  5   & 2 & 2133  &  6.6 & 97 &  6598  &1313  & 2.4 & 663 & 3289 & 634 & 1.2 \\
 500&  10  & 1 &2890   & 17.8  &122  & 8921 & 2017  & 11.2 & 1020 & 5054 & 1578 &  5.2\\
 &  30  & 0.5 & 5036 & 88.3  & 210 &  15540 &4426 & 53.2 &  2252 & 11104 & 3473 &  31.7\\
\hline
&  5  & 0.5 & 2438  &  36.9 & 111 &  7542  &1636  & 13.8 & 826 & 4098 & 1167& 7.9 \\
1000&  10 &  0.5 & 3052  & 90.5  & 133 & 9429  &  2562 &  39.5 & 1300 & 6424 & 1513 & 18.7\\
&  30   & 0.2 &5728  &  502.8 & 271 &  17740  & 5262 & 225.9 & 2679 &  13203 & 3155 & 111.9 \\
 \hline
\end{tabular}
\end{table}

Table \ref{table1} displays a comparative assessment of rAPDB-yx, PDAc-L and FulAda-PDA with the same $\beta$. The performance of these methods is tested on QCQP problems with different dimensions. The table reports the number of iterations (\texttt{Iter}), total CPU time (\texttt{Time}, in seconds), the total number of gradient computations (\#GC) and the total number of extra linesearch trial steps (\#LS) required by PDAc-L and rAPDB-yx algorithms. Since rAPDB-yx performs one additional gradient evaluation at each restart, its \#GC includes the number of restarts (\#R) as well. Note that FulAda-PDA using Subroutine \ref{subr2} requires no line search. Consequently, its \#GC equals twice \texttt{Iter}, so this quantity is not reported in the table.

From the results shown in Table \ref{table1}, we can observe that, FulAda-PDA generally outperforms rAPDB-yx and PDAc-L in terms of the total number of gradient evaluations (\#GC) and CPU time across most tested QCQP instances with different $(q, p)$. Secondly, the line-search-based methods rAPDB-yx and PDAc-L require substantial line-search overhead (\#LS), and their total gradient evaluations grow rapidly as the problem dimension $q$ increases, whereas the line-search-free FulAda-PDA avoids this extra cost.

\subsubsection{Kernel matrix learning: $\ell_2$-norm soft margin SVM}

Suppose we are given a training set consisting of feature vectors $\{a_i\}_{i=1}^q \subset \mathbb{R}^d$ and the corresponding labels $\{b_i\}_{i=1}^q \subset \{-1,+1\}$. Consider $p$ different embeddings of the data and let $K_i\in\mathbb{S}_+^q$ be the corresponding kernel matrix for $i\in[p]$. The objective of kernel matrix learning (KML) is to learn a kernel matrix $K$ belonging to a class of kernel matrices $\mathcal{K}\subset\mathbb{S}_+^q$ such that it minimizes the training error of an $\ell_2$-norm soft-margin SVM over $K\in\mathcal{K}$ --- see \cite{lanckriet2004learning} for more details. In this setting, it is assumed that the class $\mathcal{K}$ is described as a convex set generated by $\{K_i\}_{i=1}^p$,
\[
\mathcal{K} \triangleq \left\{ \sum_{i=1}^p y_i K_i :\; y_i \ge 0,\; i\in[p] \right\} \subset \mathbb{S}_+^q.
\]

Then, learning over the class $\mathcal{K}$ is formulated as
\begin{equation}\label{pro-KML}
\min_{\substack{y\in\mathbb{R}_+^p\\ \langle r,y\rangle =c}}
\max_{\substack{x\ge 0\\ \langle b,x\rangle =0}}
2x^\top \mathbf{1}_q - \sum_{i=1}^p y_i x^\top G(K_i)x - \lambda\|x\|_2^2,
\end{equation}
where $c>0$ and $\lambda\ge 0$ are model parameters, $y=[y_i]_{i\in[p]}$, $r=[\mathrm{trace}(K_i)]_{i\in[p]}$, $b=[b_j]_{j\in[q]}$, and
\[
G(K_i) \triangleq \mathrm{diag}(b)\, K_i \,\mathrm{diag}(b), \quad \forall\,i\in[p].
\]

Following \cite{aybat2026restarted}, we consider three kernel functions ($p=3$): polynomial kernel function $\phi_1(a,a')=(1+a^\top a')^2$, Gaussian kernel function $\phi_2(a,a')=\exp\big(-0.5(a-a')^\top(a-a')/0.1\big)$, and the linear kernel function $\phi_3(a,a')=a^\top a'$ to compute $K_1,K_2,K_3\in\mathbb{S}_+^q$, respectively, i.e., for $i\in\{1,2,3\}$, $[K_i]_{k_1k_2}=\phi_i(a_{k_1},a_{k_2})$ for $k_1,k_2\in[q]$, where $q$ denotes the number of data points. We set $\lambda=1$ and $c=\sum_{i=1}^3 r_i$, where $r_i=\mathrm{trace}(K_i)$ for $i=1,2,3$. The kernel matrices are normalized as in \cite{lanckriet2004learning}; thus, $\mathrm{diag}(K_i)=\mathbf{1}_q$ and $r_i=q$ for each $i=1,2,3$. Note that \eqref{pro-KML} is equivalent to
\begin{equation}\label{eq:min-max-KML}
\min_{\substack{x\ge 0\\ \langle b,x\rangle =0}}
\max_{\substack{y\in\mathbb{R}_+^p\\ \langle \mathbf{1}_p,y\rangle =1}}
\lambda\|x\|_2^2 - 2x^\top \mathbf{1}_q + \sum_{i=1}^p \frac{c}{r_i} y_i x^\top G(K_i)x,
\end{equation}
which is a special case of minimax optimization with strong convexity parameter $\mu=2$, since we set $\lambda=1$.

As in \cite{aybat2026restarted}, we consider the dataset \verb"SIDO0" \cite{Guyon2008sido} and conduct experiments with different sizes. In all cases, each feature column is normalized to have zero mean and unit standard deviation. We use MOSEK to compute the optimal solution $x^\star$, which is then used to calculate the relative error $\|x_n-x^\star\|/(1+\|x^\star\|)$ for monitoring the performance of APDB-yx, rAPDB-yx, and FulAda-PDA. Because rAPDB-yx (restart frequency is set to 100 as in \cite{aybat2026restarted}) performs best among the compared baselines in these experiments, we use it as the comparison method.

\begin{figure}[htpb]
\center
\subfigure[$q = 500$]
{\includegraphics[width=0.45\textwidth]{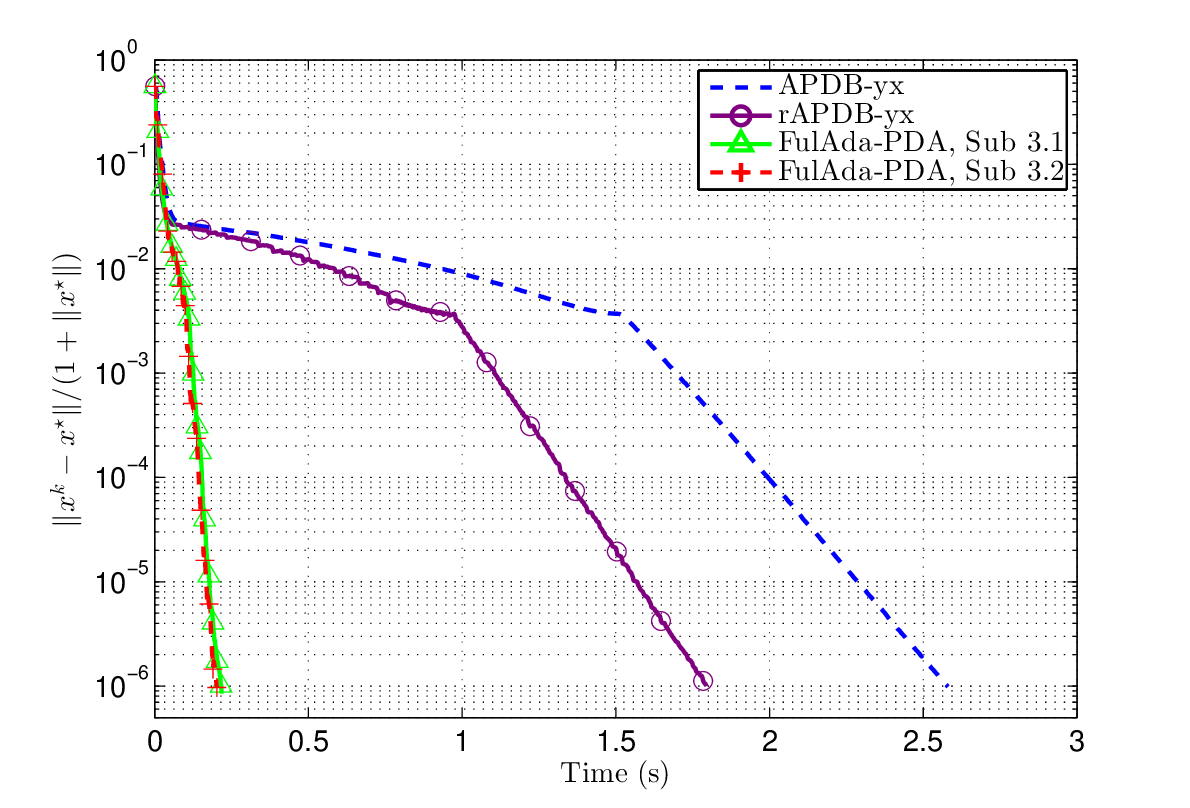}}
\subfigure[$q = 2000$]
{\includegraphics[width=0.45\textwidth]{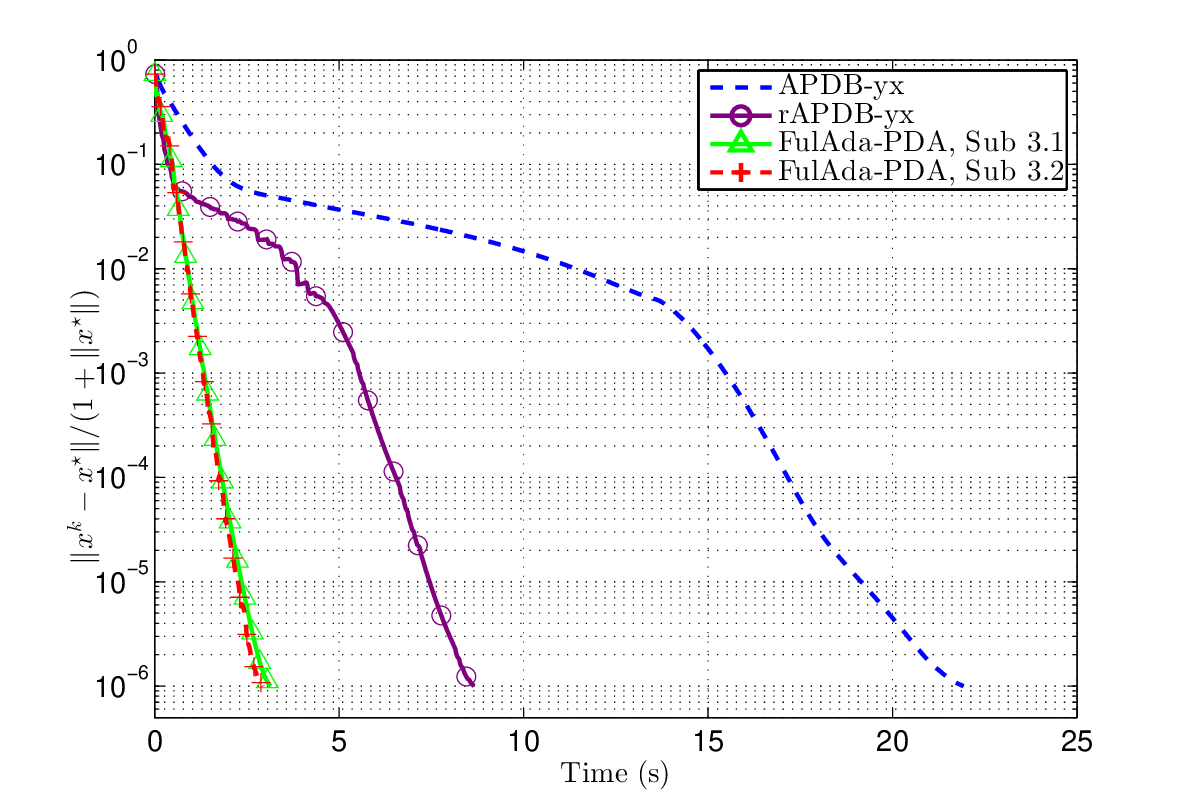}}
\caption{Convergence performance of APDB-yx, rAPDB-yx, and FulAda-PDA on the kernel matrix learning instances, measured by the relative error against CPU time.
}\label{Fig-kml}
\end{figure}

\begin{table}[htpb]
\caption{Comparison results of APDB-yx, rAPDB-yx and FulAda-PDA on the Kernel matrix learning problems with different values of $q$.}
\label{table2}
\center
\small
\begin{tabular}{|c|rccc|rccc|rc|}
\hline
 &   \multicolumn{4}{|c|}{APDB-yx}& \multicolumn{4}{|c|}{rAPDB-yx}& \multicolumn{2}{|c|}{FulAda-PDA}\\
& \multicolumn{4}{|c|}{\#GC=3$\times$\texttt{Iter}+2$\times$\#LS}& \multicolumn{4}{|c|}{\#GC=3$\times$\texttt{Iter}+2$\times$\#LS+\#R}& \multicolumn{2}{|c|}{\#GC=2$\times$\texttt{Iter}}\\
$q$  &\texttt{Iter}& \texttt{Time} &\#LS	& \#GC &\texttt{Iter}& \texttt{Time} &\#LS& \#GC& \texttt{Iter}& \texttt{Time} \\
\hline
100  &  1635 &  0.4 & 0 & 4905  & 799  & 0.3 & 0 & 2404 & 181 &  0.0  \\ 	
500  & 1259 &  2.6 & 0 & 3777  & 508  & 1.8 & 0 & 1529 & 137 & 0.2 \\
1000 & 1121 & 7.8  &  0&  3363 & 368  &  3.8 & 0 & 1107 & 172  &0.6  \\
2000 & 903 & 22.5 & 0  &  2709 & 247 & 8.7 & 0 & 743 & 276& 3.1   \\
 \hline
\end{tabular}
\end{table}

Based on the data presented in Figure \ref{Fig-kml} and Table \ref{table2}, we observe that FulAda-PDA is competitive with or outperform APDB-yx and rAPDB-yx, often using fewer iterations, fewer \#GC calls, and less CPU time. Although rAPDB-yx substantially improves upon APDB-yx and both methods avoid extra line-search trials, they require one additional gradient evaluation $\nabla_y \Phi(x^{k+1},y^k)$ per iteration (see Table \ref{Table0}) and then remain less competitive than FulAda-PDA on these tasks.

\section{Conclusions and future directions}
\label{sec-Conclusion}
This paper proposed a novel PDA with two-multiplier decoupling scheme, and introduced fully adaptive step sizes without line search for structured saddle-point problems with a special nonlinear coupling term $s(x)+\langle H(x),y\rangle$. Global pointwise convergence and (corrected) $O(1/N)$ ergodic sublinear convergence rate are established. Especially for the linear case of $H(x)=Kx$, the step sizes were computed explicitly. Under the metric subregularity of the KKT mapping,  non-ergodic R-linear convergence and $\cO(\log(1/\varepsilon))$ iteration complexity were established after entering a neighbourhood of the solution set.

To conclude, we outline possible directions for further research arising from this work.
\bi
\item[(i)] \textbf{Extensions to general coupling terms.} For a general coupling term $\Phi(x,y)$, the gradient mapping $\nabla_y \Phi(x,y)$ depends on both $x$ and $y$, unlike the special case $\nabla_y \Phi(x,y)=\nabla_y (s(x)+\langle H(x), y\rangle)=H(x)$ considered here. Extending the proposed scheme to general coupling terms is therefore nontrivial. It is natural to ask how to design iterative schemes and estimate step sizes without linesearch in the general case.
\item[(ii)] \textbf{Chambolle--Pock scheme.} This work develops an adaptive strategy within the convex-combination PDA framework of Chang and Yang \cite{ChY2020Golden,CHYZ2026}. Designing fully adaptive step sizes for the classical Chambolle--Pock PDA \cite{Chambolle2011A,Chambolle2016ergodic} remains an open problem and merits further investigation.
\item[(iii)] \textbf{Composite monotone inclusion.} Let $\cH$ and $\cG$ be two real Hilbert spaces. For the composite monotone inclusion
    \ben
    \mbox{find}~~ x \in \cH~~ \mbox{such that}~~0\in Ax+Cx+K^*M(Kx),
    \een
 where $A : \cH \rightrightarrows \cH$ is maximally monotone, $C: \cH \rightrightarrows \cH$ is cocoercive with parameter $c>0$, $M : \cG \rightrightarrows \cG$ is maximally monotone,  and $K : \cH\rightarrow  \cG$ is a bounded linear operator whose adjoint is denoted by $K^*$, it would be interesting to develop a fully adaptive primal-dual splitting method, in which the step sizes are derived from past iterates, without line search.
\ei

\section*{Acknowledgements}
The authors would like to express gratitude towards the authors of \cite{jang2026ALiA,hamedani2021primal,Malitsky2019Golden} for sharing their codes, which were used for fair comparisons in this study. The authors used ChatGPT Pro by OpenAI as an auxiliary tool to help explore the counterexample and organize parts of the
proof. The authors independently verified all calculations and arguments and assume responsibility for all content.

\bibliographystyle{abbrv}
\bibliography{files/cxktex}

\begin{thebibliography}{10}

\bibitem{Beyond2023}
A.~Alacaoglu, A.~Boehm, and Y.~Malitsky.
\newblock Beyond the golden ratio for variational inequality algorithms.
\newblock {\em Journal of Machine Learning Research}, 24, 2023.

\bibitem{aybat2026restarted}
N.~S. Aybat and J.~Wang.
\newblock Restarted accelerated primal-dual algorithms with adaptive stepsizes
  for nonlinear conic constrained convex optimization.
\newblock {\em arXiv}, 2605.29291, 2026.

\bibitem{Bertsekas1982Projection}
D.~P. Bertsekas and E.~M. Gafni.
\newblock Projection methods for variational inequalities with application to
  the traffic assignment problem.
\newblock {\em Mathematical Programming Study}, 17:139--159, 1982.

\bibitem{Bouwmans2016Handbook}
T.~Bouwmans, N.~S. Aybat, and E.~H. Zahzah.
\newblock {\em Handbook of ``Robust low-rank and sparse matrix decomposition:
  applications in image and video processing"}, volume~45.
\newblock 2016.

\bibitem{Chambolle2011A}
A.~Chambolle and T.~Pock.
\newblock A first-order primal-dual algorithm for convex problems with
  applications to imaging.
\newblock {\em Journal of Mathematical Imaging and Vision}, 40(1):120--145,
  2011.

\bibitem{Chambolle2016ergodic}
A.~Chambolle and T.~Pock.
\newblock {On the ergodic convergence rates of a first-order primal-dual
  algorithm}.
\newblock {\em {Mathematical Programming}}, {159}({1--2}):{253--287}, {SEP}
  {2016}.

\bibitem{Chang2011Libsvm}
C.-C. Chang and C.-J. Lin.
\newblock Libsvm: a library for support vector machines.
\newblock {\em ACM Transactions on Intelligent Systems and Technology (TIST)},
  2(3):1--27, 2011.

\bibitem{ChYZ2022GRPDAL}
X.~Chang, J.~Yang, and H.~Zhang.
\newblock Golden ratio primal-dual algorithm with linesearch.
\newblock {\em SIAM Journal on Optimization}, 32(3):1584--1613, 2022.

\bibitem{CHYZ2026}
X.~Chang, J.~Yang, and H.~Zhang.
\newblock A convex combination based primal-dual algorithm with linesearch for
  general convex-concave saddle point problems.
\newblock {\em IMA Journal of Numerical Analysis}, 2026.

\bibitem{ChY2020Golden}
X.~Chang and J.~F. Yang.
\newblock A golden ratio primal-dual algorithm for structured convex
  optimization.
\newblock {\em Journal of Scientific Computing}, 87, 2021.

\bibitem{GabM76}
D.~Gabay and B.~Mercier.
\newblock A dual algorithm for the solution of nonlinear variational problems
  via finite-element approximations.
\newblock {\em Computers and Mathematics with Applications}, 2:17--40, 1976.

\bibitem{GM75}
R.~Glowinski and A.~Marrocco.
\newblock Sur l'approximation, par \'el\'ements finis d'ordre un, et la
  r\'esolution, par p\'enalisation-dualit\'e, d'une classe de probl\`emes de
  {D}irichlet non lin\'eaires.
\newblock {\em R.A.I.R.O., R2}, 9(R-2):41--76, 1975.

\bibitem{Guyon2008sido}
I.~Guyon.
\newblock Sido: A pharmacology dataset, 2008.
\newblock Available at: http://www.causality.inf.ethz.ch/data/SIDO.html.
  Accessed: 2008.

\bibitem{hamedani2021primal}
E.~Y. Hamedani and N.~S. Aybat.
\newblock A primal-dual algorithm with line search for general convex-concave
  saddle point problems.
\newblock {\em SIAM Journal on Optimization}, 31(2):1299--1329, 2021.

\bibitem{He2012Convergence}
B.~He and X.~Yuan.
\newblock {Convergence analysis of primal-dual algorithms for a saddle-point
  problem: from contraction perspective}.
\newblock {\em {SIAM Journal on Imaging Sciences}}, {5}({1}):{119--149},
  {2012}.

\bibitem{jang2026ALiA}
U.~Jang, K.~Sun, W.~Yin, and E.~K. Ryu.
\newblock A{LiA}: Adaptive {L}inearized {ADMM}.
\newblock {\em arXiv:2602.15000}, 2026.

\bibitem{KlatteKummer2002}
D.~Klatte and B.~Kummer.
\newblock {\em Nonsmooth Equations in Optimization: Regularity, Calculus,
  Methods and Applications}.
\newblock Kluwer Academic Publishers, Dordrecht, 2002.

\bibitem{lanckriet2004learning}
G.~R.~G. Lanckriet, N.~Cristianini, P.~Bartlett, L.~E. Ghaoui, and M.~I.
  Jordan.
\newblock Learning the kernel matrix with semidefinite programming.
\newblock {\em Journal of Machine Learning Research}, 5:27--72, Jan 2004.

\bibitem{Latafat2025Adaptive}
P.~Latafat, A.~Themelis, L.~Stella, and P.~Patrinos.
\newblock Adaptive proximal algorithms for convex optimization under local
  {L}ipschitz continuity of the gradient.
\newblock {\em Mathematical Programming}, 213(1-2):433--471, 2025.

\bibitem{Long2026PDA}
X.-J. Long, J.-L. Nie, G.-X. Li, and Z.-Y. Peng.
\newblock An accelerated preconditioned primal-dual gradient algorithm for
  nonconvex composite optimization problems with applications.
\newblock {\em Journal of Computational Mathematics}, 44(6):1867--1889, 2026.

\bibitem{LuoTseng1993}
Z.-Q. Luo and P.~Tseng.
\newblock Error bounds and convergence analysis of feasible descent methods: a
  general approach.
\newblock {\em Annals of Operations Research}, 46:157--178, 1993.

\bibitem{Malitsky2019Golden}
Y.~Malitsky.
\newblock {Golden ratio algorithms for variational inequalities}.
\newblock {\em {Mathematical Programming}}, {184}:{383--410}, {2020}.

\bibitem{Malitsky2018A}
Y.~Malitsky and T.~Pock.
\newblock {A first-order primal-dual algorithm with linesearch}.
\newblock {\em {SIAM Journal on Optimization}}, {28}({1}):{411--432}, {2018}.

\bibitem{Malitsky2020GFBS}
Y.~Malitsky and M.~K. Tam.
\newblock {A forward-backward splitting method for monotone inclusions without
  cocoercivity}.
\newblock {\em {SIAM Journal on Optimization}}, {30(2)}:{1451--1472}, {2020}.

\bibitem{Robinson1981}
S.~M. Robinson.
\newblock Some continuity properties of polyhedral multifunctions.
\newblock {\em Mathematical Programming Study}, 14:206--214, 1981.

\bibitem{Rockafellar1970Convex}
R.~T. Rockafellar.
\newblock {\em Convex analysis}.
\newblock Princeton University Press, 1970.

\bibitem{Tseng2000A}
P.~Tseng.
\newblock A modified forward-backward splitting method for maximal monotone
  mappings.
\newblock {\em SIAM Journal on Control and Optimization}, 38(2):431--446, 2000.

\bibitem{Yang2011Alternating}
J.~Yang and Y.~Zhang.
\newblock Alternating direction algorithms for $\ell_1$-problems in compressive
  sensing.
\newblock {\em SIAM Journal on Scientific Computing}, 33(1):250--278, 2011.

\end{thebibliography}

\begin{appendix}
\section{Proof of Fact \ref{fact_mediant}}\label{proof:fact}
\begin{proof}
(i) Set $x=\frac{a_1}{a_3}, y=\frac{a_2}{a_4}$. Then $b=\frac{a_3x+a_4y}{a_3+a_4}$, so \(b\) is a convex combination of \(x\) and \(y\). Hence $\min\{x,y\}\le b\le \max\{x,y\}$, which gives $\min\left\{\frac{a_1}{a_3},\frac{a_2}{a_4}\right\}\le b$.

(ii) Apply the inequality to the following \(k+1\) positive numbers: \(k\) copies of \(\dfrac{a_1}{k}\) and one copy of \(\dfrac{b}{a_1^k}\). Their arithmetic mean is
\[
\frac{1}{k+1}\left(k\cdot\frac{a_1}{k}+\frac{b}{a_1^k}\right)
=\frac{1}{k+1}\left(a_1+\frac{b}{a_1^k}\right),
\]
and their geometric mean is
\[
\left[\left(\frac{a_1}{k}\right)^k\frac{b}{a_1^k}\right]^{1/(k+1)}
=\left(\frac{b}{k^k}\right)^{1/(k+1)}.
\]
Therefore,
\[
a_1+\frac{b}{a_1^k}
\ge (k+1)\left(\frac{b}{k^k}\right)^{1/(k+1)}
=\frac{k+1}{k^{k/(k+1)}}\,b^{1/(k+1)}\ge b^{1/(k+1)}.
\]
where the last inequality follows from $k^{k/(k+1)}<k+1$ for every integer \(k\ge1\).
\end{proof}

\section{Proof of Lemma \ref{lem_tau_bound}}\label{proof:lemma}
\begin{proof}
(i) Recall that $\tau_{-1}=\tau_0\geq d/2$. Following \cite[Section 4]{Beyond2023}, for $k \geq -1$ let us call by a \textit{tail} a maximal subsequence of consecutive elements $\tau_{k}, \tau_{k+1},\dots,\tau_{k+m} (m\geq 2)$ such that $\tau_{k+1} \geq d/2$ and the rest of the elements are all smaller:
\[
\tau_j < d/2 \quad \text{for all } j = k+2,\dots,k+m \quad \text{and} \quad \tau_{k+m+1} \geq d/2.
\]
Notice that for every such a tail, $\tau_{k+2} < \tau_{k+1}$, which means that the second option for $\tau_{k+2}$ is active. By $\tau_k+\tau_{k+2}\geq d$ from Lemma \ref{lem_bound-linear}, we have $\tau_k \geq d/2$ due to $\tau_{k+2}< d/2$. As a result, we can partition step size sequence $\{\tau_i\}_{i=-1}^N$ into a non-overlapping sequence of the tail pairs (possibly empty), and elements larger or equal than $d/2$.

It is sufficient to show the bound for the tail pairs in our partition. Since the second option is active for $\tau_{k+2}$, from Lemma \ref{lem_bound-linear}, we have $\tau_{k+2} \geq \frac{C_1}{\tau_k}$ or $\tau_{k+2} \geq \frac{C_1}{\tau_k^3}$.  For elements $\tau_{k+4},\dots,\tau_{k+m}$ only the first option can occur, since otherwise there will be a contradiction with the result (i). For $\tau_{k+3}$, we consider the first and second options, i.e.,
\[
\tau_{k+3} \geq \rho_1 \tau_{k+2} \quad \text{or} \quad (\tau_{k+3} \geq \frac{C_1}{\tau_{k+1}} \quad \text{or} \quad \tau_{k+3} \geq \frac{C_1}{\tau_{k+1}^3}) .
\]
Recall $\rho_1=\frac{3(2-\zeta)}{4+\zeta}>1$, let $\mu_m: = \frac{\rho_1^{m-1}-1}{\rho_1-1}$. Since $\lim_{m\to\infty}\frac{1}{md}(C_1\mu_m)^{1/i}=\infty$ for $i=2$ and $i=4$, we define
\be\label{def:r}
r:=\min\left\{\frac{1}{2}, ~~\min_{m\ge 2}\frac{1}{md}(C_1\mu_m)^{1/2}, ~~\min_{m\ge 2}\frac{1}{md}(C_1\mu_m)^{1/4}\right\}>0.
\ee

\bi
\item For the first option of $\tau_{k+3}$, we have
\ben
\sum_{j=k}^{k+m}\tau_j &\geq& \tau_k+\tau_{k+1}+\tau_{k+2}+\rho_1\tau_{k+2}+\cdots+ \rho_1^{m-2}\tau_{k+2}\\
&=& \tau_k+\tau_{k+1}+\tau_{k+2}(1+\rho_1+\cdots+ \rho_1^{m-2})\\
&=& \tau_k+\tau_{k+1}+\tau_{k+2}\mu_m\\
&\geq& \left\{\ba{c}\frac{d}{2}+\tau_k+\frac{C_1\mu_m}{\tau_k}
\geq \frac{d}{2} + (C_1\mu_m)^{1/2}\\
\frac{d}{2}+\tau_k+\frac{C_1\mu_m}{\tau_k^3}\geq \frac{d}{2} + (C_1\mu_m)^{1/4}
\ea\right.\\
&\geq& rd+ mrd=rd(m+1),
\een
where the last inequality follows from the choice of constant $r$ in \eqref{def:r}.
\item For the second case, we have
\ben
\sum_{j=k}^{k+m}\tau_j &\geq& (\tau_k+\tau_{k+2})+\tau_{k+1}+\tau_{k+3}+\rho_1\tau_{k+3}+\cdots+ \rho_1^{m-3}\tau_{k+3}\\
&=& (\tau_k+\tau_{k+2})+\tau_{k+1}+\tau_{k+3}\mu_{m-1}\\
&\geq& \left\{ \ba{c}d+\tau_{k+1}+\frac{C_1 \mu_{m-1}}{\tau_{k+1}}\geq 2rd+(C_1 \mu_{m-1})^{1/2},\\
d+\tau_{k+1}+\frac{C_1 \mu_{m-1}}{\tau_{k+1}^3}\geq 2r d+(C_1 \mu_{m-1})^{1/4},
\ea\right. \\
&\geq& rd(m+1),
\een
where the last inequality follows from \eqref{def:r}.
\ei
Consequently, setting $C_2=rd$ and recalling that the remaining elements are always greater or equal than $d/2$, the result can be obtained.

(ii) For any $\underline{\delta}\in(0,1)$, define a subsequence $S:=\{n_i : i \geq 1\} = \{n : \delta_n \geq \underline{\delta}\}$. If $\{n_i : i \geq 1\}$ is not infinite, there exists a sufficiently large $M_1\geq 1$ such that $\delta_n < \underline{\delta} < 1$ for all $n\geq M_1$. This implies for any $N>M_1$ that,
\ben
\sum_{i=-1}^{N} \tau_i &=&\sum_{i=-1}^{M_1-1} \tau_i+\sum_{i=M_1}^{N} \tau_i\\
&\leq&\sum_{i=-1}^{M_1-1} \tau_i+\tau_{M_1}\sum_{i=M_1}^{N} \underline{\delta}^{i-M_1}\\
&\leq&\sum_{i=-1}^{M_1-1} \tau_i+\frac{\tau_{M_1}}{1-\underline{\delta}}<+\infty,
\een
which contradicts with (i).

In the sequel, we prove that, there exist an infinite subsequence $\{n_j : j \geq 1\}$ of $S$ such that $\tau_{n_j} \ge C_2/2$. Assume, for contradiction, that subsequence $\{n_j : j \geq 1\}$ is not infinite. Then there exists $M_2 \ge 1$ such that $\tau_{n_i} < C_2/2$ for all ${n_i} \geq M_2$ and $n_i\in S$. Noticing $\delta_{n_i}\geq \underline{\delta}$ for all $n_i\in S$, all step sizes after increment or no update ($\delta_{n_i}\geq1$) are less than $C_2$ when ${n_i} \geq M_2$, this implies that $\tau_{n} < C_2/2$ for all $n\geq M_2$. For $N > M_2$, we have
\[
\sum_{i=-1}^N \tau_i = \sum_{i=-1}^{M_2-1} \tau_i + \sum_{i=M_2}^N \tau_i < \sum_{i=-1}^{M_2-1} \tau_i + C_2(N-M_2+1)/2.
\]
Dividing both sides by $N+2$:
\[
\frac{1}{N+2}\sum_{i=-1}^N \tau_i < \frac{1}{N+2}\sum_{i=-1}^{M_2} \tau_i + C_2\frac{N-M_2+1}{2(N+2)}.
\]
As $N \to \infty$, the right-hand side tends to $C_2/2$, which contradicts $\frac{1}{N+2}\sum_{i=-1}^{N} \tau_i \geq C_2$. This completes the proof.
\end{proof}

\section{Proof of Theorem \ref{thm22-linear}}\label{proof:thm22-linear}
\begin{proof}
By Lemma~\ref{lem_tau_bound}, we have $s_N = \sum_{n=-1}^N\tau_n-2\tau_0 \geq C_2 N-2\tau_0$. This implies that, there exists an integer $N_0\geq 1$ and $C_3\in(0, C_2)$ such that $s_N \geq C_2 N-2\tau_0\geq C_3 N$ for any $N\geq N_0$. Recall that $H(x)=Kx$ is linear, so $\langle Kx, y\rangle$ is convex for any $y\in \R^p$ and then Jensen's inequality
\be\label{Jensen}
J\big({\hat x}_N,{\hat w}_N,y\big) \leq {1 \over s_N} \sum_{n=1}^N \tau_n  J(x_n,w_n,y)
\ee
holds for any $y\in \R^p$. Combining \eqref{thm2-1}, \eqref{Jensen} and the definition  of $J(\cdot)$ in \eqref{def:Js}, we obtain
\be\label{ineq_them3.2}
\Psi({\hat x}_N,{\hat w}_N)-\Psi^{\star}+\langle y, H( {\hat x}_N)-{\hat w}_N\rangle\leq \mathcal{E}_1(y) / (2s_N).
\ee
By taking the maximum of both sides of \eqref{ineq_them3.2} over $\|y\|\leq c_1$ and defining $C= \sup_{y} \{\mathcal{E}_1(y): \,  \|y\|\leq c_1\} / (2C_3) > 0$, we obtain
\be\label{key-result3}
\Psi({\hat x}_N,{\hat w}_N)-\Psi^{\star}+c_1\|H({\hat x}_N)-{\hat w}_N\|\leq C/N,~~\forall N\geq N_0,
\ee
which implies $\Psi({\hat x}_N,{\hat w}_N)-\Psi^{\star}\leq C/N$.
Furthermore, since ${\cal L}({x^{\star}},{w^{\star}},{y^{\star}}) \leq {\cal L}({\hat x}_N,{\hat w}_N,{y^{\star}})$, $H({x^{\star}}) = {w^{\star}}$ and $\|{y^{\star}}\| \leq c_1/2$, we have
\begin{eqnarray}\label{jy-53}
\Psi^{\star}-\Psi({\hat x}_N,{\hat w}_N)&\leq&\langle {y^{\star}}, H({\hat x}_N)-{\hat w}_N\rangle
 \leq (c_1/2)\|H({\hat x}_N)-{\hat w}_N\|,
\end{eqnarray}
which together with \eqref{key-result3} implies
\begin{eqnarray*}
c_1\|H({\hat x}_N)-{\hat w}_N\|&\leq& \Psi^{\star} - \Psi({\hat x}_N,{\hat w}_N)+  C / N
\leq  (c_1/2)\|H({\hat x}_N)-{\hat w}_N\|+  C / N.
\end{eqnarray*}
Hence, we obtain $\|H{\hat x}_N-{\hat w}_N\|\leq 2C/(c_1N)$ and
$|\Psi({\hat x}_N,{\hat w}_N)-\Psi^{\star}| \leq C/N$ for any $N\geq N_0$.
\end{proof}

\end{appendix}
\end{document}